\documentclass[11pt,oneside,a4paper,reqno]{amsart}
\usepackage[T1]{fontenc}
\usepackage[a4paper,top=2.5cm,bottom=2.5cm,left=2.25cm,right=2.25cm]{geometry}
\usepackage{amssymb}
\usepackage[expansion=false]{microtype}
\usepackage{xcolor}
\usepackage[hypertexnames=false,colorlinks=true,linkcolor=blue!45!black,citecolor=blue!45!black,urlcolor=blue!45!black]{hyperref}
\newtheorem{theorem}{Theorem}[section]
\newtheorem{lemma}[theorem]{Lemma}
\newtheorem{proposition}[theorem]{Proposition}

\theoremstyle{definition}
\newtheorem{example}[theorem]{Example}
\newcommand{\T}{\mathbb T}
\newcommand{\C}{\mathbb C}
\newcommand{\R}{\mathbb R}

\newcommand{\ee}{\mathrm e}
\newcommand{\ii}{\mathrm i}
\newcommand{\Toep}{\operatorname{Toep}}
\newcommand{\code}[1]{\texttt{#1}}
\title{Constant sums of powered distances on a circle and the Nikolov--Rafailov conjecture}
\author{Tirasan Khandhawit}
\address{Department of Mathematics, Faculty of Science, Mahidol University, Bangkok, Thailand}
\email{\href{mailto:tirasan.kha@mahidol.ac.th}{tirasan.kha@mahidol.ac.th}}
\hypersetup{pdftitle={Constant sums of powered distances on a circle and the Nikolov–Rafailov conjecture},pdfauthor={Tirasan Khandhawit},pdfkeywords={Powered distances, Riesz potentials, regular polygons, Toeplitz matrices, computer-assisted proof}}

\date{}
\begin{document}
\begin{abstract}
We study the Nikolov--Rafailov conjecture that if the sum of the $(2n-2)$th powers of the distances to $n$ distinct planar points is constant on a circle of positive radius, then the points form a regular $n$-gon on a concentric circle. Starting from the Fourier equations, we combine two Fej\'er tests for each pair of source points. Using logarithmic derivatives and a polynomial expansion, we establish a sufficient matrix positivity criterion for the conjecture. We certify the required matrix inequalities for $3\le n\le606$ by rigorous computation, thereby proving the conjecture in this range. We also show that the coefficient and logarithmic generator criteria both first fail at $n=607$. A separate minimum-principle argument establishes rigidity for every $n\ge3$ when the points lie in the closed testing disk. The conjecture remains open for unrestricted radii when $n\ge607$.
\end{abstract}
\maketitle
\pagestyle{plain}

\section{Introduction}

Let $W=\{w_1,\ldots,w_n\}$ be a set of $n\ge3$ distinct points in $\C$. We consider the potential $f_W\colon\C\to\R$ given by
\begin{equation}\label{potential}
 f_W(z)=\sum_{j=1}^n |z-w_j|^{2n-2}.
\end{equation}
If $W$ is the vertex set of a regular $n$-gon, then $f_W$ is constant on every circle concentric with the polygon. Indeed, the restriction to such a circle is a trigonometric polynomial of degree at most $n-1$. Rotation through $2\pi/n$ leaves it invariant, so its only possible frequency is zero. Nikolov and Rafailov asked whether constancy on a single circle $\Gamma$ of positive radius at this exponent forces the points to form a regular $n$-gon on a circle concentric with $\Gamma$ \cite{NR11,NR13}. In particular, the conjecture asks whether constancy forces all distances to the center of $\Gamma$ to agree.

\begin{theorem}\label{finite}
Let $3\le n\le606$ and let $W$ be a set of $n$ distinct points in the plane. If $f_W$ is constant on a circle $\Gamma$ of positive radius, then $W$ is the vertex set of a regular $n$-gon on a circle concentric with $\Gamma$.
\end{theorem}

\begin{theorem}[Testing-disk theorem]\label{disk}
Let $n\ge3$ and let $W$ be a set of $n$ distinct points in the closed disk bounded by a circle $\Gamma$ of positive radius. If $f_W$ is constant on $\Gamma$, then $W$ is the vertex set of a regular $n$-gon on a circle concentric with $\Gamma$.
\end{theorem}

For each $n\ge3$, the paired Fej\'er tests and the logarithmic derivatives of the radial weights show analytically that positivity of a finite family of explicit matrices suffices for rigidity. We certify these matrix inequalities by rigorous computation for $3\le n\le606$, proving Theorem~\ref{finite}. At $n=607$ a coefficient matrix and the logarithmic generator each admit a strictly negative quadratic form. The conjecture for arbitrary radii remains open from this dimension onward. Theorem~\ref{disk} follows separately from a minimum principle.

The study of these sums goes back to Stolarsky's work on powered chord lengths for points on the unit circle \cite[Theorem~1.2]{Stolarsky}. Nikolov and Rafailov allowed the testing circle to have a different radius from the polygon's circumcircle \cite{NR11}. They observed that constancy on one circle at all the powers $2,4,\ldots,2n-2$ suffices for the converse \cite[Remark~2.3]{NR11}. At the single exponent $2n-2$, they proved the three-point case and the converse under constancy on every circle around a common center \cite[Propositions~2 and~3 in the preprint version]{NR13}. The 2011 remark also reports a four-point verification without a proof. Bosuwan and Ruengrot proved the equal-radius case, the four-point case with equally spaced angles, and the case of prime $n$ with equally spaced angles and rational radii after normalization \cite[Propositions~1--3]{BR}. Example~\ref{four} gives a hand proof for four points with arbitrary radii.

Nikolov and Rafailov also considered sums of $(|z-w_j|^2+H)^{n-1}$, with $H\ge0$. They noted that the shift arises when the testing circle and the source points lie in parallel planes at distance $\sqrt H$ \cite[Section~2 and Remark~1 in the preprint version]{NR13}. Bosuwan formulated the corresponding single-circle conjecture and proved it for three points \cite[Conjecture~2.2 and Corollary~2.5]{Bos20}.

The exponent in the Riesz convention $|z-w|^{-s}$ is $s=2-2n$. If the sources are constrained to a fixed circle concentric with the testing circle, rotation invariance makes the mean of $f_W$ on the testing circle independent of the source angles. The minimum is at most this mean and the maximum is at least the mean, with equality in either bound exactly when the potential is constant. This is the connection with the max--min and min--max problems in \cite{BR}. Hardin, Kendall and Saff give a polarization theorem for nonincreasing convex functions of geodesic distance \cite{HKS}. Related settings include logarithmic equilibrium potentials of planar conductors \cite[Theorem~1.12]{Saff} and pair energies for completely monotone functions of squared chord length \cite{CK}. Our hypothesis concerns the potential of an unknown configuration on a prescribed testing circle.

The starting point for both proofs is the same. At equal radii the Fourier equations reduce to power sums, and a nonnegative trigonometric polynomial detects the regular polygon. At unequal radii the same polynomial gives a test centered at each source point. For the unrestricted radii in Theorem~\ref{finite}, we combine the tests at both ends of each pair and seek positivity of their sum. Section~\ref{generator} completes the reduction to matrix positivity, and Section~\ref{cert} gives the finite certification. For Theorem~\ref{disk}, the test at an outermost point suffices. Section~\ref{elliptic} proves its positivity by examining an interior minimum of an explicit polynomial.

While preparing the final version of this manuscript, we became aware of a recent preprint by Shmalo. He proves the shifted single-circle conjecture for $3\le n\le18$ for every shift $H\ge0$. For arbitrary $n$, he proves rigidity if each source with distance $a<b$ from the center satisfies $ab\le R_0^2+H$, where $b$ is the largest source distance and $R_0$ is the testing radius \cite[Theorem~1.2]{Shmalo}. He also proves a quantitative stability theorem \cite[Theorem~1.3]{Shmalo}. At $H=0$, his radial condition includes Theorem~\ref{disk}, our outermost-point tests coincide, and the testing-disk arguments use the same differential operator and minimum principle \cite[Sections~3--4]{Shmalo}. Both analyses give $n=19$ as the first failure of the unshifted directed scalar test \cite[Proposition~1.4 and Section~9]{Shmalo}. These overlapping results were obtained independently. Our paired-contribution method and its coefficient certificates establish rigidity with unrestricted radii for $3\le n\le606$.

\section{Fourier characterization}\label{fourier}

Let $c$ and $\rho>0$ be the center and radius of $\Gamma$. Set $W'=\{(w_j-c)/\rho:1\le j\le n\}$. Substituting $z=c+\rho\zeta$ in \eqref{potential} gives
\[
 f_W(c+\rho\zeta)=\rho^{2n-2} f_{W'}(\zeta).
\]
Thus constancy is preserved by translation and scaling, and the inverse similarity sends a regular polygon centered at zero to a regular polygon centered at $c$. We henceforth take the testing circle to be $\T=\{z\in\C:|z|=1\}$ and write $W$ for the normalized configuration.

For a single point $w$, the binomial expansion on $\T$ gives
\[
 |z-w|^{2n-2}
  =(1-wz^{-1})^{n-1}(1-\overline w z)^{n-1}
  =\sum_{a,b=0}^{n-1}\binom{n-1}{a}\binom{n-1}{b}
       (-w)^a(-\overline w)^b z^{b-a},
\]
where we have $\overline z=z^{-1}$ for $z\in\T$. We fix $a-b=k$ for $1\le k\le n-1$ to obtain the coefficient of $z^{-k}$. When $a=b+k$, we have $(-w)^{b+k}(-\overline w)^b=(-1)^kw^k|w|^{2b}$, so the coefficient is $(-1)^kw^kp_k(|w|^2)$, where
\begin{equation}\label{radial}
 p_k(x)=\sum_{j=0}^{n-1-k}\binom{n-1}{j}\binom{n-1}{j+k}x^j .
\end{equation}
The coefficient of $z^k$ is its complex conjugate. By uniqueness of the coefficients of a finite Fourier expansion, we obtain the following characterization, due to Bosuwan and Ruengrot \cite[Theorem~1]{BR}.

\begin{proposition}\label{fourierchar}
The function $f_W$ is constant on $\T$ if and only if
\begin{equation}\label{complexeq}
 \sum_{j=1}^n w_j^k p_k(|w_j|^2)=0,\qquad 1\le k\le n-1 .
\end{equation}
\end{proposition}

The system \eqref{complexeq} is the algebraic form of the conjecture. Its $n-1$ equations are polynomial in the $w_j$ and their conjugates $\overline w_j$, since $|w_j|^2=w_j\overline w_j$. We seek to show that its nonzero solutions with distinct entries are precisely the vertex lists of regular $n$-gons centered at the origin. The all-zero solution represents the configuration in which every point is the center.

To analyze the system further, we use the polar form $w_j=r_j\ee^{\ii\theta_j}$ and define $f_k(r)=r^kp_k(r^2)$. At $r_j=0$ the angle can be chosen arbitrarily. Then \eqref{complexeq} becomes
\begin{equation}\tag{*}\label{equations}
 \sum_{j=1}^n f_k(r_j)\ee^{\ii k\theta_j}=0,
 \qquad 1\le k\le n-1.
\end{equation}
This is the principal system we study. At each frequency $k$, the radius determines the weight $f_k(r_j)$ and the angle determines the phase $\ee^{\ii k\theta_j}$. The weight is positive for $r_j>0$ and zero at the origin. When the radii are equal and positive, the common weight divides out, leaving ordinary angular power sums. On a regular polygon centered at the origin these sums vanish by the geometric series formula. Write $R=\max_j r_j$. The arguments below also apply to lists with repetitions as long as $R>0$.

\section{Fej\'er tests and paired contributions}\label{angular}

\subsection{The equal-radius case}

The Fej\'er kernel is
\begin{equation}\label{Fejer}
 F_n(\theta)=\frac{1}{n}\left|\sum_{\ell=0}^{n-1}\ee^{\ii\ell\theta}\right|^2
 =1+2\sum_{k=1}^{n-1}\left(1-\frac{k}{n}\right)\cos(k\theta).
\end{equation}
The expansion counts $n-k$ pairs of indices with difference $k$. The kernel is nonnegative, has value $n$ at zero, and vanishes exactly at the nonzero multiples of $2\pi/n$ modulo $2\pi$, by the geometric series formula.

The equal-radius classification follows from Nikolov and Rafailov \cite[Proposition~1 in the preprint version]{NR13} and Bosuwan and Ruengrot \cite[Proposition~1]{BR}. We give a Fej\'er proof that also prepares the test at unequal radii.

\begin{proposition}[Equal-radius classification]\label{equalradii}
Every solution of \eqref{equations} with a common positive radius is a regular $n$-gon centered at the origin.
\end{proposition}
\begin{proof}
Divide \eqref{equations} by the common radial weight at each frequency. The resulting power sums vanish, so \eqref{Fejer} gives $\sum_jF_n(\theta_j-\theta_i)=n$ for every $i$. The term at $j=i$ accounts for $n$, and nonnegativity forces all the other terms to vanish. Thus every pair of angles differs by a nonzero multiple of $2\pi/n$ modulo $2\pi$. The $n$ distinct phases exhaust one rotated copy of the $n$th roots of unity.
\end{proof}

The Fej\'er kernel is the unique nonnegative trigonometric polynomial of degree at most $n-1$ with mean one and value $n$ at zero. The values of any such trigonometric polynomial at the angles $2\pi j/n$, $0\le j<n$, sum to $n$. Its value at zero accounts for the entire sum, so it vanishes at the remaining angles. Nonnegativity makes the angular derivative vanish there. Multiplying by $z^{n-1}$ for $z=\ee^{\ii\theta}$ gives a polynomial of degree at most $2n-2$ with these $n-1$ double zeros, which determine it up to a factor. The mean fixes the factor.

\subsection{The directed test}

For a point $i$ with $r_i>0$, divide the $k$th equation in \eqref{equations} by $f_k(r_i)\ee^{\ii k\theta_i}$ and take real parts. Using the coefficients in \eqref{Fejer} gives the kernel
\begin{equation}\label{K}
 K(r,s,\theta)=1+2\sum_{k=1}^{n-1}\left(1-\frac{k}{n}\right)\frac{f_k(r)}{f_k(s)}\cos(k\theta),
 \qquad r\ge0,\quad s>0 .
\end{equation}
Here $s$ is the radius of the source point at which we center the test. When $r=s$, the kernel is $F_n$. For a solution of \eqref{equations}, the real-part identities give $\sum_jK(r_j,r_i,\theta_j-\theta_i)=n$. The term at $j=i$ is still $F_n(0)=n$, so the same saturation identity holds.
\begin{equation}\label{row}
 \sum_{j\ne i}K(r_j,r_i,\theta_j-\theta_i)=0
 \qquad\text{for each }i\text{ with }r_i>0 .
\end{equation}
The signs of the individual terms can now depend on the radii. At an outermost point, it is enough to control the kernel for $r<s$.

\begin{lemma}[Test at an outermost point]\label{outer}
If $K(r,R,\theta)>0$ for every $0\le r<R$ and every $\theta$, then every solution of \eqref{equations} with outer radius $R>0$ has all its radii equal to $R$.
\end{lemma}
\begin{proof}
Take an index $i$ at radius $R$. In \eqref{row}, every other point at $R$ contributes a nonnegative value of $F_n$, and a point of smaller radius would contribute a positive term. Thus all points have radius $R$.
\end{proof}

Lemma~\ref{outer} will prove the testing-disk theorem. For $s=R$, the kernel in \eqref{K} coincides with Shmalo's outermost-point test at $H=0$ \cite[Proposition~3.2]{Shmalo}. His result for shifted sums gives positivity through $n=18$ and an obstruction for every $n\ge19$ already at zero shift \cite[Theorem~1.2, Proposition~1.4 and Section~9]{Shmalo}. Appendix~\ref{app:directed} certifies the positive range at zero shift. To see the obstruction, fix $0<x<1$. The leading terms of $f_k$ give
\[
 \lim_{R\to\infty}K(xR,R,\theta)
 =1+2\sum_{k=1}^{n-1}\left(1-\frac{k}{n}\right)x^{2n-2-k}\cos(k\theta).
\]
At $\theta=2\pi/n$ the polynomial on the right vanishes at $x=1$. Its derivative there is $-2(n-1)+\sin^{-2}(\pi/n)$ by the finite geometric series calculation in \cite[Section~9]{Shmalo}. This is positive for $n\ge19$ since $\sin(\pi/n)<\pi/n$ and $n^2/(n-1)\ge 19^2/18>2\pi^2$. The polynomial is therefore negative for some $x<1$ sufficiently close to one. For such an $x$, $K(xR,R,2\pi/n)$ is negative for sufficiently large $R$. At $n=19$ a direct rational example is $R=1000$, $r/R=9985/10000$ and $\cos\theta=9463/10000$, for which $K<-3/5000$. This loss of sign motivates combining the two directions.

\subsection{Paired contributions}\label{pairs}

Equation~\eqref{row} gives a zero sum for every source point of positive radius. We may therefore weight these identities by a positive function of the radius and add them. For two positive radii $r,s$, the resulting contribution for their unordered pair is $a(s)K(r,s,\theta)+a(r)K(s,r,\theta)$, where $a$ is the weight function. This allows one directed contribution to compensate for the other. We seek weights for which each combined contribution has a tractable sign.

Inversion in the testing circle suggests how to choose $a$. For $w\ne0$ and $|z|=1$, we have $|z-w|=|w|\,|z-1/\overline w|$. The inverted source has radius $1/|w|$ and the same angle as $w$. Comparing the Fourier coefficients of the two powered distances gives
\begin{equation}\label{reciprocity}
 f_k(r)=r^{2n-2}f_k(1/r).
\end{equation}
The same power occurs for every $k$. Dividing by its square root gives the Laurent polynomial
\[
 g_k(r)=r^{-(n-1)}f_k(r)=r^{-(n-1-k)}p_k(r^2),
 \qquad g_k(r)=g_k(1/r)\quad (r>0).
\]
The reciprocal symmetry of $g_k$ makes $h_k(y)=g_k(\ee^y)$ an even function of $y$. To choose the pair weights, write
\[
 \frac{f_k(r)}{f_k(s)}
 =\left(\frac rs\right)^{n-1}\frac{g_k(r)}{g_k(s)}.
\]
Choosing $a(s)=s^{2n-2}$ gives both weighted quotients the common prefactor $(rs)^{n-1}$. Equalizing the two prefactors for every pair determines the weights up to a common factor.

\begin{proposition}\label{identity}
For $r,s>0$, define the paired contribution by
\[
 V(r,s,\theta)
 =s^{2n-2}K(r,s,\theta)
 +r^{2n-2}K(s,r,\theta).
\]
Set $V(0,s,\theta)=V(s,0,\theta)=s^{2n-2}$
for $s\ge0$. Every solution of \eqref{equations}
satisfies
\begin{equation}\label{zero}
 \sum_{1\le i<j\le n}
 V(r_i,r_j,\theta_i-\theta_j)=0.
\end{equation}
Moreover, for $r,s>0$,
\begin{equation}\label{cosh}
\begin{split}
 \frac{V(r,s,\theta)}{2(rs)^{n-1}}
 ={}&\cosh\left((n-1)\log\frac rs\right)\\
 &+2\sum_{k=1}^{n-1}\left(1-\frac{k}{n}\right)
 \cosh\left(\log\frac{g_k(r)}{g_k(s)}\right)
 \cos(k\theta).
\end{split}
\end{equation}
\end{proposition}
\begin{proof}
Multiply \eqref{row} by $r_i^{2n-2}$ and sum over $i$ with $r_i>0$. Since $K$ is even in the angle, the two terms with positive radii in each unordered pair give $V$. A point at zero contributes $K(0,s,\theta)=1$ in the test at $s>0$, giving the single term $s^{2n-2}$. Two zero points appear in neither test. These values agree with the radial limits. For fixed $s>0$, the factor $r^{2n-2}/f_k(r)$ tends to zero as $r\downarrow0$, since $f_k(r)$ has order $r^k$. At the double origin the nonconstant terms are bounded by constants times $s^{2n-2-k}r^k+r^{2n-2-k}s^k$.

For \eqref{cosh}, the constant terms are $r^{2n-2}+s^{2n-2}$. After dividing by $2(rs)^{n-1}$ these give $\cosh((n-1)\log(r/s))$. At frequency $k$ the normalized multiplier is the average of $g_k(r)/g_k(s)$ and its reciprocal. The identity $(a+a^{-1})/2=\cosh(\log a)$ gives the stated formula.
\end{proof}

The normalized contribution in \eqref{cosh} is invariant under simultaneous inversion of $r$ and $s$. At $r=s>0$ it is $F_n(\theta)$. Its first derivative in $r$ vanishes there, since every hyperbolic cosine has argument zero.

\begin{proposition}[Paired scalar criterion]\label{criterion}
Fix $n$. If $V(r,s,\theta)>0$ for every $0<r<s$ and every $\theta$, then every solution of \eqref{equations} with $R>0$ has all its radii equal.
\end{proposition}
\begin{proof}
At equal positive radii the unnormalized contribution is $2r^{2n-2}F_n(\theta)\ge0$. Therefore all terms of \eqref{zero} are nonnegative. Two unequal positive radii would give a strictly positive term, as would a point at zero paired with one at $R$. Thus the radii are all equal and positive.
\end{proof}

\section{Reduction to matrix positivity}\label{generator}

\subsection{Quadratic forms of the directed and paired tests}\label{matrixform}

We can collect the equations in a matrix by assigning frequency $k$ to the $k$th subdiagonal and its conjugate to the corresponding superdiagonal. We write $\Toep(c_0,\ldots,c_{n-1})$ for the real symmetric Toeplitz matrix with $(a,b)$ entry $c_{|a-b|}$, indexed from $0$ to $n-1$. For a reference radius $s>0$, define
\[
 T(r,s)=\Toep\left(1,\frac{f_1(r)}{f_1(s)},\ldots,
                         \frac{f_{n-1}(r)}{f_{n-1}(s)}\right),\qquad r\ge0 .
\]
The denominators normalize each frequency by its weight at $s$. Thus $T(0,s)=I$ and $T(s,s)=J$, where $J$ is the all-ones matrix. To insert the phase from the $j$th point, use
\[
 D_j=\operatorname{diag}(1,\ee^{\ii\theta_j},\ldots,\ee^{\ii(n-1)\theta_j}).
\]
The $(a,b)$ entry of $D_jT(r_j,s)D_j^*$ for $a-b=k>0$ is $f_k(r_j)\ee^{\ii k\theta_j}/f_k(s)$. The opposite entry is its conjugate, and the main diagonal is one. Hence \eqref{equations} is equivalent, for any fixed $s>0$, to
\begin{equation}\label{matrixbalance}
 \sum_{j=1}^n D_jT(r_j,s)D_j^*=nI .
\end{equation}
This reformulation requires no sign assumptions on the summands. To combine the diagonals, take the quadratic form on the angular vector $z_\theta=(1,\ee^{\ii\theta},\ldots,\ee^{\ii(n-1)\theta})^T$. For $A=\Toep(c_0,\ldots,c_{n-1})$ this gives
\begin{equation}\label{form}
 \frac{1}{n}z_\theta^*Az_\theta=c_0+2\sum_{k=1}^{n-1}\left(1-\frac{k}{n}\right)c_k\cos(k\theta).
\end{equation}
Each entry with $b-a=k$ contributes $c_k\ee^{\ii k\theta}$, and there are $n-k$ entries on this diagonal. The opposite diagonal contributes the conjugate sum. This is the same count as in the expansion of the Fej\'er kernel. In particular,
\[
 K(r,s,\theta)=\frac1n z_\theta^*T(r,s)z_\theta .
\]
To recover \eqref{row} from \eqref{matrixbalance}, take $s=r_i>0$ and evaluate on $z_{\theta_i}$. Since $D_j^*z_{\theta_i}=z_{\theta_i-\theta_j}$, dividing by $n$ gives the sum of the directed terms. It equals $n$, of which the $j=i$ term accounts for all. In particular, positive definiteness of $T(r,R)$ for all $0\le r<R$ implies the hypothesis of Lemma~\ref{outer}.

The same linear combination that defines $V$ gives the normalized paired matrix for $r,s>0$,
\[
 M(r,s)=\frac{s^{2n-2}T(r,s)+r^{2n-2}T(s,r)}{2(rs)^{n-1}} .
\]
By \eqref{form}, its quadratic form on $z_\theta$, divided by $n$, is $V(r,s,\theta)/(2(rs)^{n-1})$. Its diagonal and successive off-diagonals are the hyperbolic cosines in \eqref{cosh}. In particular, $M(r,r)=J$.

Proposition~\ref{criterion} only requires the form to be positive on the vectors $z_\theta$ at unequal radii. Positive definiteness tests all nonzero vectors and so gives the scalar inequality for all angles at once. More generally, the Fej\'er--Riesz factorization \cite[Section~1]{DR} says that a nonnegative trigonometric polynomial of degree at most $n-1$ is the squared modulus of $\sum_{j=0}^{n-1}u_j\ee^{\ii j\theta}$. Multiplying its frequency $k$ by $c_{|k|}$ and evaluating at $\theta$ gives $(D_\theta u)^*A(D_\theta u)$, with $D_\theta=\operatorname{diag}(\ee^{\ii j\theta})_{j=0}^{n-1}$. Thus $A\succeq0$ is exactly the condition that the multiplier preserve nonnegativity for every such input polynomial. The angular test applies it only to $F_n$. For example, the angular form of $\Toep(1,0,5/4)$ is $1+\tfrac56\cos(2\theta)>0$, yet the matrix has eigenvalue $-1/4$.

\subsection{A logarithmic derivative test}

To obtain the off-diagonal arguments in \eqref{cosh} by integration, define
\begin{equation}\label{slopes}
 b_k(y)=\frac{h_k'(y)}{h_k(y)},\qquad y\ge0.
\end{equation}
Let $B_{n-1}(y)=\Toep(n-1,b_1(y),\ldots,b_{n-1}(y))$.

\begin{lemma}\label{integral}
Let $r,s>0$ with $r\ne s$, and let $[a,b]$
be the interval with endpoints $|\log r|$
and $|\log s|$. If $a<b$ and $B_{n-1}(y)$
is positive definite for all $y\in[a,b]$,
then $M(r,s)$ is positive definite.
The conclusion also holds when $a=b$,
with no condition on $B_{n-1}$.
\end{lemma}

\begin{proof}
Since $M(r,s)=M(s,r)$, we may assume that
$a=|\log s|$ and $b=|\log r|$.
By evenness of $h_k$, we have
\[
 \int_a^b b_k(y)\,dy
 =\log\frac{h_k(b)}{h_k(a)}
 =\log\frac{g_k(r)}{g_k(s)}.
\]
Thus the off-diagonal entries of
$\int_a^b B_{n-1}(y)\,dy$ are precisely
the arguments of the corresponding
hyperbolic cosines in $M(r,s)$.

To obtain the desired diagonal,
put $\Delta=|\log r-\log s|$ and define
\begin{equation}\label{correction}
 L=\int_a^b B_{n-1}(y)\,dy
   +(n-1)(\Delta-b+a)I.
\end{equation}
Since $\Delta\ge b-a$, the diagonal correction
is positive semidefinite. If $a<b$,
the integral is positive definite by
hypothesis. If $a=b$, the radii are reciprocal and
$L=(n-1)\Delta I\succ0$ since $r\ne s$.
Hence $L\succ0$ in either case.

By construction, $M(r,s)$ is obtained
by applying $\cosh$ entrywise to $L$.
Writing $L^{\circ j}$ for the entrywise
$j$th power, we have
\[
 M(r,s)=J+\frac{L^{\circ2}}{2!}
          +\frac{L^{\circ4}}{4!}+\cdots,
\]
where $J$ is the all-ones matrix.
By the Schur product theorem, all terms
are positive semidefinite and
$L^{\circ2}$ is positive definite.
Consequently, $M(r,s)\succeq L^{\circ2}/2!\succ0$.
\end{proof}

\subsection{Clearing denominators}

Set $v=\ee^{2y}-1\ge0$ and $d_k=n-1-k$. Since $h_k(y)=\ee^{-d_k y}p_k(\ee^{2y})$, define
\begin{equation}\label{qs}
 q_k(v)=p_k(1+v),\qquad
 s_k(v)=2(1+v)q_k'(v)-d_k q_k(v).
\end{equation}
Substituting $h_k(y)=\ee^{-d_k y}q_k(v)$ into \eqref{slopes} gives $b_k(y)=s_k(v)/q_k(v)$, since $dv/dy=2(1+v)$. Appendix~\ref{app:framework} identifies these polynomials with the frozen raw modes. Write
\[
 q_k(v)=\sum_{j=0}^{d_k}q_{k,j}v^j,\qquad
 s_k(v)=\sum_{j=0}^{d_k}s_{k,j}v^j .
\]
All $q_k(v)$ are positive for $v\ge0$. Let $Q=\prod_{k=1}^{n-1}q_k$ and put
\[
 P_k=\frac{s_k}{n-1}\prod_{\substack{1\le j\le n-1\\j\ne k}}q_j
             =\frac{s_k Q}{(n-1)q_k},\qquad 1\le k\le n-1 .
\]
These polynomials give the first row of the cleared matrix up to the common factor $n-1$. Each has degree at most $D=\deg Q=(n-1)(n-2)/2$. Write
\[
 Q(v)=\sum_{\ell=0}^{D}Q_\ell v^\ell,\qquad P_k(v)=\sum_{\ell=0}^{D}P_{k,\ell}v^\ell .
\]
The coefficient matrices $C_\ell^{(n)}$ are given by
\begin{equation}\label{poly}
 Q(v)B_{n-1}\big(\tfrac12\log(1+v)\big)
 =(n-1)\Toep(Q(v),P_1(v),\ldots,P_{n-1}(v))
 =\sum_{\ell=0}^{D} C_\ell^{(n)}v^\ell .
\end{equation}
In particular, $C_\ell^{(n)}$ has first row $(n-1)(Q_\ell,P_{1,\ell},\ldots,P_{n-1,\ell})$. Every factor of $Q$ has positive coefficients in every degree up to its own degree, so $Q_\ell>0$ for $0\le\ell\le D$. Dividing by the main diagonal gives the unit-diagonal matrices
\begin{equation}\label{app:target}
 a_{k,\ell}=\frac{P_{k,\ell}}{Q_\ell},\qquad
 A_\ell=\Toep(1,a_{1,\ell},\ldots,a_{n-1,\ell}),\qquad
 C_\ell^{(n)}=(n-1)Q_\ell A_\ell .
\end{equation}
Substituting this into \eqref{poly} gives
\begin{equation}\label{convexgenerator}
 \frac{1}{n-1}B_{n-1}\big(\tfrac12\log(1+v)\big)
 =\sum_{\ell=0}^{D}\frac{Q_\ell v^\ell}{Q(v)}A_\ell .
\end{equation}
The weights are nonnegative for $v\ge0$ and sum to one. At $y=0$, evenness of $h_k$ gives $b_k(0)=0$, so $A_0=I$ and its weight is strictly positive at every finite $v\ge0$. At the other endpoint, \eqref{qs} gives $b_k(y)\to d_k$ as $y\to\infty$. Taking this limit in \eqref{convexgenerator} gives $A_D=\Toep(1,d_1/(n-1),\ldots,d_{n-1}/(n-1))$.

\begin{proposition}[Coefficient criterion]\label{matrixcriterion}
Fix $n\ge3$. If $A_\ell$ is positive semidefinite for every $1\le\ell\le D$, then every solution of \eqref{equations} with $R>0$ has all its radii equal.
\end{proposition}
\begin{proof}
The convex combination in \eqref{convexgenerator} is positive definite because $A_0=I$ has positive weight and every other $A_\ell$ is positive semidefinite. Thus $B_{n-1}(y)\succ0$ for every $y\ge0$. By Lemma~\ref{integral}, $M(r,s)\succ0$ at unequal positive radii, so \eqref{form} gives $V(r,s,\theta)>0$ for every $\theta$. Proposition~\ref{criterion} gives equality of the radii.
\end{proof}

Dividing any pair $(q_k,s_k)$ by a positive common factor divides $Q$ and every numerator polynomial by that factor. It therefore rescales every $C_\ell^{(n)}$ and preserves every $A_\ell$. This is useful for exact expansion at small $n$.

\begin{example}[Four points]\label{four}
For $n=4$ we have
\[
 p_1(x)=3+9x+3x^2,\qquad p_2(x)=3+3x,\qquad p_3(x)=1.
\]
Equations \eqref{qs} and \eqref{app:target} give the normalized matrices
\[
\begin{aligned}
 A_0&=I_4, & A_1&=\Toep(1,8/45,1/9,0),\\
 A_2&=\Toep(1,8/21,5/21,0), & A_3&=\Toep(1,2/3,1/3,0).
\end{aligned}
\]
They are positive definite by direct application of Sylvester's criterion. Proposition~\ref{matrixcriterion} gives equality of the radii, and Proposition~\ref{equalradii} gives the unrestricted four-point result.
\end{example}

\section{Certifying matrix positivity}\label{cert}

By Proposition~\ref{matrixcriterion}, it suffices to prove that $A_\ell$ is positive semidefinite for $1\le\ell\le D$. We prove the stronger statement that all these matrices are positive definite for $3\le n\le606$. Example~\ref{four} obtains the entries by exact expansion. At $n=606$, the products defining the $P_k$ have degrees up to $182{,}710$ and involve large integers even before the division by $n-1$. Since positive definiteness is stable under sufficiently small perturbations, we can replace exact expansion by approximations with rigorous error bounds.

Fourier reconstruction reduces the work of building the approximate matrices. It reuses evaluations at the same roots of unity to approximate many coefficient ratios. Interpolation reduces the number of direct eigenvalue checks. We certify lower bounds at selected degrees, then use them to bound the matrices between those degrees. The proof proceeds from the polynomial properties used in reconstruction to the error bounds for the approximations and then to the positivity tests.

Suppose $\widetilde a_{k,\ell}$ approximates $a_{k,\ell}$ with $|a_{k,\ell}-\widetilde a_{k,\ell}|\le\varepsilon_\ell$ for every $1\le k\le n-1$. Set
\[
 \widetilde A_\ell=\Toep(1,\widetilde a_{1,\ell},\ldots,\widetilde a_{n-1,\ell}).
\]
An off-diagonal first-row entry occurs at most twice in any row of a symmetric Toeplitz matrix. The largest absolute row sum bounds its operator norm, as follows by applying the matrix to an eigenvector in a coordinate of maximum absolute value. The difference has zero main diagonal, so
\begin{equation}\label{cert:rownorm}
 \|A_\ell-\widetilde A_\ell\|_{\mathrm{op}}
 \le 2\sum_{k=1}^{n-1}|a_{k,\ell}-\widetilde a_{k,\ell}|
 \le 2(n-1)\varepsilon_\ell .
\end{equation}
For any unit vector, passing from the quadratic form of $\widetilde A_\ell$ to that of $A_\ell$ loses at most this norm. Taking the minimum over unit vectors gives
\begin{equation}\label{cert:perturbation}
 \lambda_{\min}(A_\ell)\ge \lambda_{\min}(\widetilde A_\ell)-2(n-1)\varepsilon_\ell.
\end{equation}
Thus a lower bound $\lambda_{\min}(\widetilde A_\ell)\ge\gamma_\ell>2(n-1)\varepsilon_\ell$ suffices. We need to construct the entrywise approximations with certified $\varepsilon_\ell$, then find lower eigenvalue bounds for the approximate matrices that can absorb those errors.

\subsection{Properties of the radial polynomials}\label{cert:polynomials}

The reconstruction uses the locations of the roots of $q_k$ and a coefficientwise comparison of $s_k$ and $q_k$. Both follow from a generating polynomial for the binomial sum \eqref{radial}.

\begin{lemma}\label{roots}
Every nonconstant $p_k$ has simple negative real roots, so every nonconstant $q_k$ has simple real roots less than $-1$.
\end{lemma}
\begin{proof}
Write $m=n-1$ locally. The binomial sum for $p_k(x)$ is the coefficient of $z^{d_k}$ in $(1+z)^m(1+xz)^m$. By the Jacobi binomial formula \cite[(18.5.8)]{DLMF}, the same sum is
\[
 p_k(x)=(1-x)^{d_k}\mathsf P_{d_k}^{(k,k)}\!\left(\frac{1+x}{1-x}\right)
 \qquad (x\ne1),
\]
where $\mathsf P_{d_k}^{(k,k)}$ is the Jacobi polynomial. Its $d_k$ zeros are simple and lie in $(-1,1)$ by the classical zero theorem for orthogonal polynomials \cite[\S18.2(vi)]{DLMF}. The inverse substitution $x=(t-1)/(t+1)$ sends them to distinct negative zeros of $p_k$. Its degree is $d_k$, so this accounts for all its zeros. Since $q_k(v)=p_k(1+v)$, the roots of $q_k$ are less than $-1$.
\end{proof}

\begin{lemma}\label{radial-coefficients}
For $1\le k\le n-1$ and $0\le j\le d_k$,
\begin{equation}\label{ratio}
 q_{k,j}=\binom{n-1}{j}\binom{2n-2-j}{d_k-j},\qquad
 s_{k,j}=\frac{(n-1+k)j}{2n-2-j}\,q_{k,j}.
\end{equation}
Consequently $0\le s_{k,j}\le d_kq_{k,j}$ and
\begin{equation}\label{cert:domination}
 0\le P_{k,\ell}\le\frac{d_k}{n-1}Q_\ell,\qquad
 0\le a_{k,\ell}\le1 .
\end{equation}
\end{lemma}
\begin{proof}
Put $m=n-1$ and write $q_k^{(m)},s_k^{(m)}$ when comparing adjacent values of $m$. Substituting $x=1+v$ in the generating polynomial above, choose $j$ factors contributing $vz$ and then $d_k-j$ factors contributing $z$ from the remaining $2m-j$ factors. This gives the first formula of \eqref{ratio}.

The same generating polynomial expresses $h_k(y)=\ee^{-d_ky}p_k(\ee^{2y})$ as the coefficient of $z^{d_k}$ in $(1+2z\cosh y+z^2)^m$. If $k<m$, differentiation in $y$ gives $2m\sinh y$ times the coefficient of $z^{d_k-1}$ in $(1+2z\cosh y+z^2)^{m-1}$. This coefficient is $\ee^{-(d_k-1)y}q_k^{(m-1)}(v)$, where $v=\ee^{2y}-1$. On the other hand, \eqref{qs} gives $h_k'(y)=\ee^{-d_ky}s_k^{(m)}(v)$. Using $2\sinh y=\ee^{-y}v$ yields the polynomial identity
\[
 s_k^{(m)}(v)=mvq_k^{(m-1)}(v)\qquad(1\le k<m).
\]
For $k=m$ we have $s_m=0$. Applying the first coefficient formula with $m-1$ gives $s_{k,j}=j\binom mj\binom{2m-1-j}{d_k-j}$ for $1\le j\le d_k$, and $s_{k,0}=0$. Division by $q_{k,j}$ gives the second formula of \eqref{ratio}. The ratio is at most $d_k$ because $j\le d_k$. Multiplying the coefficientwise comparison by $Q/q_k$, which has positive coefficients, proves \eqref{cert:domination}.
\end{proof}

\subsection{Certified approximation of the coefficient ratios}\label{cert:fourier}

Fix $n$ and a target degree. We rescale the polynomials so that the denominator coefficient at that degree is large relative to the absolute reconstruction error. We then use one grid of sample points for an interval of degrees.

For $\rho>0$ and any $F\in\{Q,P_1,\ldots,P_{n-1}\}$, write
\[
 \widehat F(z)=\frac{F(\rho z)}{Q(\rho)}
          =\sum_{\ell=0}^D\widehat F_\ell z^\ell .
\]
All these polynomials have nonnegative coefficients. Moreover, $\widehat Q(1)=1$ and $\widehat F_\ell\le\widehat Q_\ell$ by \eqref{cert:domination}. In the desired ratio the factor $\rho^\ell/Q(\rho)$ cancels:
\begin{equation}\label{cert:tiltedratio}
 a_{k,\ell}=\frac{\widehat P_{k,\ell}}{\widehat Q_\ell}.
\end{equation}

To make an absolute error useful at an interior target degree $\ell_*$, we maximize $\widehat Q_{\ell_*}=\rho^{\ell_*}Q_{\ell_*}/Q(\rho)$. These normalized denominator coefficients are precisely the weights of $A_\ell$ in \eqref{convexgenerator} when $v=\rho$. Maximizing the target weight is equivalent to minimizing $Q(\rho)/\rho^{\ell_*}$. This is the maximum-modulus radius criterion for coefficient extraction \cite[\S7, (7.3)]{Bornemann}, since the nonnegative coefficients give $\max_{|z|=\rho}|Q(z)|=Q(\rho)$. The minimizing equation is $\rho Q'(\rho)/Q(\rho)=\ell_*$. To see how to use it, write the roots of $Q$ as $-\alpha_i$ with multiplicity. Then
\begin{equation}\label{cert:logderiv}
 \mu(r)=r\frac{d}{dr}\log Q(r)=\sum_{i=1}^D\frac{r}{r+\alpha_i},\qquad
 \sigma^2(r)=r\mu'(r)=\sum_{i=1}^D\frac{r\alpha_i}{(r+\alpha_i)^2}.
\end{equation}
In particular $\mu$ increases from $0$ to $D$, so the minimizing equation has a unique solution for $0<\ell_*<D$. The expression for $\sigma^2$ is also a sum over the factors $q_k$. We denote the part from $q_k$ by $\sigma_k^2(r)=(r\,d/dr)^2\log q_k(r)$. Both quantities are evaluated by differentiating the polynomials at positive real arguments. The roots are used only in the proof.

The quantity $\sigma^2(\rho)$ also equals $\sum_{u=0}^D (u-\mu(\rho))^2\widehat Q_u$ by differentiating $\log Q(\rho)$ twice with respect to $\log\rho$. It measures the spread of the rescaled coefficients about $\mu(\rho)$.

The replay proposes $\rho$ by approximately solving the minimizing equation. It uses a nearby interior target at the endpoints so that $\rho$ is finite. Then it proposes an interval of integer degrees $[L,U]\subseteq[0,D]$ around $\mu(\rho)$, using $\sigma(\rho)$ to set its width. The same evaluations can serve all degrees in this interval. The proof requires $\rho>0$ and that the interval contain the requested degrees. It checks the denominator separately at each degree. The estimated minimizer and the width serve only to propose the window.

\paragraph{Extraction on a finite grid.}

For an even integer $N\ge2$, put $\zeta=\exp(2\pi\ii/N)$. The sum of $\zeta^{j(u-\ell)}$ over $0\le j<N$ is $N$ if $u\equiv\ell\pmod N$ and zero otherwise. Thus roots-of-unity orthogonality gives the finite form of the trapezoidal aliasing identity \cite[Section~3]{TW}.
\begin{equation}\label{cert:alias}
 \sum_{j=0}^{N-1}\widehat F(\zeta^j)\zeta^{-j\ell}
 =N\sum_{\substack{0\le u\le D\\u\equiv\ell\pmod N}}\widehat F_u .
\end{equation}
For $N>D$ only the term at $\ell$ remains. A smaller grid is useful when the other terms, called aliases, are small. The next estimate also allows some of the grid points to be omitted.

\begin{lemma}[Errors from the grid and omitted nodes]\label{cert:grid}
Fix $\rho>0$, integers $0\le L\le U\le D$, and an even integer $N\ge2$. For an integer $0\le J\le N/2$ let $T_\ell^{(J)}(F)$ be the exact sum over the retained nodes:
\begin{equation}\label{cert:retained}
 T_\ell^{(J)}(F)=
 \sum_{\substack{-N/2<j\le N/2\\ |j|\le J}}
 \widehat F(\zeta^j)\zeta^{-j\ell}.
\end{equation}
The node $-1$ occurs once when $J=N/2$. For $\lambda>0$ set
\begin{equation}\label{cert:aliastail}
 E_{\mathrm{alias}}=
 \frac{Q(\rho\ee^\lambda)}{Q(\rho)}\ee^{-\lambda(L+N)}
 +\frac{Q(\rho\ee^{-\lambda})}{Q(\rho)}\ee^{\lambda(U-N)}.
\end{equation}
The first term is taken as zero if $L+N>D$, and the second as zero if $U-N<0$. For $J<N/2$ set
\begin{equation}\label{cert:freq}
 E_{\mathrm{omit}}=
 \exp\!\left(-2\bigl(\sigma^2(\rho)-\max_k\sigma_k^2(\rho)\bigr)
                \sin^2\!\frac{\pi(J+1)}{N}\right),
\end{equation}
and set $E_{\mathrm{omit}}=0$ if $J=N/2$. Then for every integer $\ell\in[L,U]$ and $F\in\{Q,P_1,\ldots,P_{n-1}\}$,
\begin{equation}\label{cert:analyticerror}
 |T_\ell^{(J)}(F)-N\widehat F_\ell|
 \le N(E_{\mathrm{alias}}+E_{\mathrm{omit}}).
\end{equation}
\end{lemma}
\begin{proof}
By \eqref{cert:alias} an alias lies at $u\ge L+N$ or $u\le U-N$, and $\widehat F_u\le\widehat Q_u$. For any integer $a$,
\[
 \sum_{u\ge a}\widehat Q_u
 \le \ee^{-\lambda a}\widehat Q(\ee^\lambda),\qquad
 \sum_{u\le a}\widehat Q_u
 \le \ee^{\lambda a}\widehat Q(\ee^{-\lambda}),
\]
by bounding each summand by its exponentially weighted value. These two inequalities give $NE_{\mathrm{alias}}$.

For a factor with root $-\alpha$, direct multiplication gives
\[
 \left|\frac{\alpha+\rho\ee^{\ii\theta}}{\alpha+\rho}\right|^2
 =1-\frac{4\alpha\rho}{(\alpha+\rho)^2}\sin^2(\theta/2).
\]
Taking the product and using $1-x\le\ee^{-x}$ gives $|\widehat Q(\ee^{\ii\theta})|\le\exp(-2\sigma^2(\rho)\sin^2(\theta/2))$. In $\widehat P_k$ the factor $q_k(\rho z)/q_k(\rho)$ is replaced by $s_k(\rho z)/((n-1)q_k(\rho))$. The replacement has modulus at most one on $|z|=1$ by \eqref{ratio}, so the same estimate holds with $\sigma^2-\sigma_k^2$ in place of $\sigma^2$. For each omitted node the absolute angle on the centered grid is at least $2\pi(J+1)/N$ and at most $\pi$. Thus its contribution has modulus at most $E_{\mathrm{omit}}$. There are at most $N$ omitted nodes. Adding the two bounds proves \eqref{cert:analyticerror}.
\end{proof}

For the four-point case in Example~\ref{four}, the defining products give $Q=90+135v+63v^2+9v^3$ and $P_2=15v+15v^2+3v^3$. At $\rho=2$, $\widehat Q_1=30/76$ and $\widehat P_{2,1}=10/(3\cdot76)$, so $a_{2,1}=1/9$. For $Q$ and $\ell=1$, the full sum with $N=2$ includes degree three and is $2(30+8)/76$. The full sum with $N=4$ is exactly $4\cdot30/76$.

The Arb replay uses the fixed scale $S=2^{40}$. After proposing $\rho$ and $[L,U]$, it proposes $\lambda>0$ and a power of two $N$ and increases $N$ until $NS E_{\mathrm{alias}}<1/4$. With this grid fixed it increases $J$ until $NS E_{\mathrm{omit}}<1/4$, allowing the full grid. It verifies the two strict comparisons using rigorous enclosures. The initial guesses for $\lambda$ and $N$ and the manner of reaching a suitable $J$ affect the cost. Acceptance uses the resulting inequalities. Appendix~\ref{app:tails} gives the validation details.

To evaluate \eqref{cert:retained}, the replay pairs conjugate terms to form a real dot product. It encloses the polynomial values and trigonometric weights in Arb and rounds them at scale $S$. The rounded dot product gives an integer $H_\ell(F)$, so the computed approximation to the retained sum is $Y_\ell(F)=H_\ell(F)/S$. Let $\kappa=1+2J$, the number of real terms when a zero imaginary term is allowed at the node $-1$. Operand rounding contributes less than $4\kappa/S$ to the absolute error, and the integer dot product contributes less than $(\kappa+1)/S$. Thus $|Y_\ell(F)-T_\ell^{(J)}(F)|<(5\kappa+1)/S$ by Lemma~\ref{app:dot}. Together the two analytic errors are less than $1/(2S)$, so
\begin{equation}\label{cert:totalerror}
 |Y_\ell(F)-N\widehat F_\ell|\le\delta,\qquad
 \delta=(5\kappa+2)/S .
\end{equation}

\begin{lemma}[From coefficient errors to entrywise errors]\label{cert:entries}
Suppose \eqref{cert:totalerror} holds for $Q,P_1,\ldots,P_{n-1}$ at degree $\ell$, and $Y_\ell(Q)>\delta$. At scale $W=2^{32}$ use the entries and common error bound
\[
 \widetilde a_{k,\ell}
 =\frac1W\left\lfloor W\,\frac{Y_\ell(P_k)}{Y_\ell(Q)}\right\rfloor,\qquad
 \varepsilon_\ell=\frac1W
     \left(1+\left\lceil\frac{2\delta W}{Y_\ell(Q)}\right\rceil\right).
\]
Then $|a_{k,\ell}-\widetilde a_{k,\ell}|\le\varepsilon_\ell$ for $1\le k\le n-1$.
\end{lemma}
\begin{proof}
The denominator check gives a strictly positive lower endpoint for the interval containing $N\widehat Q_\ell$. By \eqref{cert:tiltedratio} the exact terms cancel in $Y_\ell(P_k)-a_{k,\ell}Y_\ell(Q)$. Since $0\le a_{k,\ell}\le1$,
\begin{equation}\label{cert:ratioerror}
 \left|\frac{Y_\ell(P_k)}{Y_\ell(Q)}-a_{k,\ell}\right|
 \le\frac{\delta(1+a_{k,\ell})}{Y_\ell(Q)}
 \le\frac{2\delta}{Y_\ell(Q)} .
\end{equation}
Rounding down adds less than $1/W$. This gives the stated bound.
\end{proof}

A small denominator can make the enclosure too wide even after the denominator check passes. The positivity test uses the actual $\varepsilon_\ell$ from the lemma. With the main diagonal kept equal to one, the lemma supplies the approximate matrices required in \eqref{cert:rownorm}.

\subsection{Certifying positive definiteness}\label{cert:positive}

For a single degree $\ell$, \eqref{cert:perturbation} reduces the problem to finding a lower bound for $\lambda_{\min}(\widetilde A_\ell)$ that exceeds $2(n-1)\varepsilon_\ell$. Direct diagonal dominance can be too weak. If $\widetilde A_\ell-\gamma I\succ0$ for a trial value $\gamma>0$, an exact Cholesky factor would satisfy $GG^T=\widetilde A_\ell-\gamma I$, leaving residual $\gamma I$. This suggests using a numerical shifted factor to remove most of $\widetilde A_\ell$ as a Gram matrix, then estimating the smallest eigenvalue of the residual by its diagonal and row sums.

\begin{lemma}[Gram residual bound]\label{cert:gram}
Let $H$ be real symmetric, let $G$ be a real matrix with the same number of rows, and put $E=H-GG^T$. Then
\[
 \lambda_{\min}(H)\ge
 \min_i\Big(E_{ii}-\sum_{j\ne i}|E_{ij}|\Big)\ge
 \min_i\Big(2E_{ii}-\sum_j|E_{ij}|\Big).
\]
\end{lemma}
\begin{proof}
Gershgorin's theorem bounds $\lambda_{\min}(E)$ below by the first minimum. Adding $GG^T$ can only increase the quadratic form. The last inequality follows from $2E_{ii}-|E_{ii}|\le E_{ii}$.
\end{proof}

In the verification, a numerical estimate of the smallest eigenvalue suggests the shift, and a numerical Cholesky factorization and rounding give a candidate $G$. The lemma applies to any $G$, so it requires no accuracy estimate for the numerical eigenvalue or factorization. The bound $\gamma_\ell$ on the computed center follows from the residual of that candidate against the unshifted matrix. Appendix~\ref{app:chords} gives the exact integer test. At a single degree it suffices that the bound satisfy $\gamma_\ell>2(n-1)\varepsilon_\ell$.

\begin{example}[Gram residual for four points]\label{cert:four}
Use $A_3$ from Example~\ref{four} as its own center. It has first row $(1,2/3,1/3,0)$. Its second and third rows both have off-diagonal absolute sum $5/3$, so direct diagonal dominance gives no positive bound. Take
\[
 G=\frac16\begin{pmatrix}
 5&0&0&0\\
 4&3&0&0\\
 2&4&2&0\\
 0&4&3&2
 \end{pmatrix},\qquad
 108(A_3-GG^T)=\begin{pmatrix}
 33&12&6&0\\
 12&33&12&0\\
 6&12&36&6\\
 0&0&6&21
 \end{pmatrix}.
\]
The four diagonal margins on the right are $15,9,12,15$. Thus $\gamma_3=1/12$ is valid by Lemma~\ref{cert:gram}.
\end{example}

Computing a separate Gram factor for every $\ell$ would require a large number of dense matrix factorizations. Lower bounds at two degrees give a bound on every matrix on the segment between their centers. We can use this bound at an intermediate degree if its true matrix is close enough to the segment. The entrywise approximations already obtained let us check that distance directly.

\begin{lemma}[Interval and singleton tests]\label{cert:interval}
Suppose $\lambda_{\min}(\widetilde A_a)\ge\gamma_a>0$ and $\lambda_{\min}(\widetilde A_b)\ge\gamma_b>0$ for $a<b$. At $a\le\ell\le b$ put $\lambda=(\ell-a)/(b-a)$ and define the entrywise discrepancy
\[
 e_{k,\ell}=\widetilde a_{k,\ell}
       -(1-\lambda)\widetilde a_{k,a}-\lambda\widetilde a_{k,b},
       \qquad 1\le k\le n-1 .
\]
Then $A_\ell$ is positive definite if
\begin{equation}\label{cert:intervaltest}
 2\sum_{k=1}^{n-1}|e_{k,\ell}|+2(n-1)\varepsilon_\ell
 < (1-\lambda)\gamma_a+\lambda\gamma_b.
\end{equation}
For a single degree $a$, it suffices that $2(n-1)\varepsilon_a<\gamma_a$.
\end{lemma}
\begin{proof}
The quadratic form of $(1-\lambda)\widetilde A_a+\lambda\widetilde A_b$ on a unit vector is at least $(1-\lambda)\gamma_a+\lambda\gamma_b$. Subtracting this interpolated matrix from $A_\ell$ gives a Toeplitz matrix with zero main diagonal. Each off-diagonal first-row entry is $e_{k,\ell}+a_{k,\ell}-\widetilde a_{k,\ell}$ and has absolute value at most $|e_{k,\ell}|+\varepsilon_\ell$. The row-sum estimate in \eqref{cert:rownorm} bounds the operator norm of the difference by the left side of \eqref{cert:intervaltest}. Subtracting this norm from the interpolated bound gives a strictly positive lower bound for $\lambda_{\min}(A_\ell)$. The singleton test is \eqref{cert:perturbation}.
\end{proof}

The margins in \eqref{cert:intervaltest} are for the computed centers at the endpoints. The entries and discrepancies are checked at every degree in the interval, including the endpoints. Interpolation saves Gram calculations and uses no smoothness or monotonicity assumption on the sequence of matrices.

For four points, use the exact matrices as centers and take $\gamma_0=1$ and $\gamma_3=1/12$ from Example~\ref{cert:four}. At $\ell=1,2$, the discrepancy triples $(e_{1,\ell},e_{2,\ell},e_{3,\ell})$ are $(-2/45,0,0)$ and $(-4/63,1/63,0)$, respectively. With zero entrywise errors, the tests are $4/45<25/36$ and $10/63<7/18$. The two endpoint bounds therefore suffice for both intermediate matrices.

\begin{proposition}[Finite certificate]\label{computation}
For $3\le n\le606$ and $0\le\ell\le D$, the normalized coefficient matrix $A_\ell$ is positive definite.
\end{proposition}
\begin{proof}[Computer-assisted proof]
The frozen calculation \cite{archive} partitions the degrees into consecutive blocks. For each block the Fourier sums give $Y_\ell(Q)$ and $Y_\ell(P_k)$ with the error bound \eqref{cert:totalerror}. Lemma~\ref{cert:entries} uses the denominator check and rounding to give the entries $\widetilde a_{k,\ell}$ and their bounds $\varepsilon_\ell$. At selected degrees the integer Gram calculation certifies a margin on $\widetilde A_\ell$. These degrees are called anchors. Each accepted interval uses two anchors and satisfies \eqref{cert:intervaltest} at every covered degree. An accepted singleton satisfies the strict singleton bound at its one anchor. The indexing and coverage checks in Appendix~\ref{app:records} ensure that accepted intervals and singletons together cover every degree from $0$ to $D$ in every certified dimension.
\[
\begin{array}{r|r|r|r}
 \text{Matrices}&\text{Dimensions}&\text{Blocks}&\text{Anchors}\\ \hline
 36{,}908{,}024&604&9{,}328&26{,}998
\end{array}
\]
The anchor count records where center margins were proved. The matrix count includes every degree, since each discrepancy is checked even where no separate margin was computed.

The computation was replayed twice in full. One uses the production node evaluator. The other encloses the nodes directly in Arb ball arithmetic, computes the approximate entries and error bounds, certifies margins on its own centers, and rechecks every recorded interval and singleton. The replays share the coefficient reconstruction and matrix acceptance routines. The proof uses the Arb enclosures and the associated integer tests. Appendix~\ref{app:reproduction} specifies the trusted arithmetic and reproduction procedure.
\end{proof}

The runs used an Apple M2 with macOS and 8~GiB of RAM. Production used four workers and took about 32.4 minutes, with a peak aggregate resident set size of 1.62~GB. The same-backend replay took about 32.4 minutes and the rigorous Arb replay about 107.1 minutes. These are recorded aggregate wall times for the runs, excluding development and reconciliation. Replay memory was not measured.

\begin{proof}[Proof of Theorem~\ref{finite}]
Proposition~\ref{computation} gives the hypothesis of Proposition~\ref{matrixcriterion} for each $3\le n\le606$. Hence all the radii are equal in any nonzero solution of \eqref{equations}, and Proposition~\ref{equalradii} gives the regular polygon. The inverse similarity carries its center back to the center of the original testing circle.
\end{proof}

\section{Limitations of the matrix criteria}\label{limits}

The coefficient test gives a sufficient condition for positivity of the logarithmic generator. The generator in turn gives a sufficient condition for positivity of the paired matrix. In the geometric argument the paired matrix is tested only through \eqref{form}, on the vectors $z_\theta$. These distinctions matter at the first dimension outside the certified range.

\begin{theorem}[First failure of the coefficient and generator criteria]\label{firstfailure}
The least $n\ge3$ for which some $A_\ell$ fails to be positive semidefinite is $607$. The least $n\ge3$ for which the logarithmic generator $B_{n-1}(y)$ fails to be positive semidefinite at some $y\ge0$ is also $607$. More precisely, at $n=607$ the normalized matrix $A_{88240}$ and the logarithmic generator at $y=\tfrac12\log(730/221)$ each have a negative eigenvalue. The corresponding raw matrix $C_{88240}^{(607)}$ also has a negative eigenvalue. The least dimension for failure of positive definiteness is the same in both cases.
\end{theorem}
\begin{proof}
Positive definiteness in all smaller dimensions follows from Proposition~\ref{computation} and \eqref{convexgenerator}. At $n=607$, a nonzero integer vector gives a strictly negative form for $A_{88240}$. The positive scaling in \eqref{app:target} gives the same sign for the raw matrix. Appendix~\ref{app:negative} gives both the direct coefficient extraction and an integer calculation of the normalized bound. For the generator at $\ee^{-2y}=221/730$, the same appendix gives a strictly negative upper bound by pairing the first row with the weights of a separate vector and rounding each rational term upward. Together with positivity through $606$, these strict signs prove both minimality claims.
\end{proof}

By \eqref{convexgenerator}, a negative form for the generator at any $y\ge0$ gives a negative form for at least one $A_\ell$. The separate coefficient certificate locates a specific failure at $\ell=88240$. An indefinite coefficient matrix alone does not imply failure of generator positivity.

The following table records the established ranges without restrictions on the radii. In the paired tests the two positive radii are unequal.
\[
\renewcommand{\arraystretch}{1.18}
\begin{array}{lcl}
 \text{Criterion or conclusion} & \text{Established range} & \text{Failure or open range}\\[2pt]
 \text{Directed Toeplitz matrix }T(r,R) & 3\le n\le8 & \text{First failure at }n=9\\
 \text{Directed scalar test }K & 3\le n\le18 & \text{First failure at }n=19\\
 \text{Coefficient matrices }A_\ell & 3\le n\le606 & \text{First failure at }n=607\\
 \text{Logarithmic generator }B_{n-1} & 3\le n\le606 & \text{First failure at }n=607\\
 \text{Paired matrix }M & 3\le n\le606 & \text{Obstruction at }n=32769\\
 \text{Paired scalar test }V & 3\le n\le606 & \text{Open for }n\ge607\\
 \text{Geometric rigidity} & 3\le n\le606 & \text{Open for }n\ge607
\end{array}
\]
The directed matrix and scalar tests use $0\le r<R$ and require positivity on all nonzero vectors and on the angular vectors $z_\theta$, respectively. At $n=9$ the matrix test first fails, while the angular test remains positive through $n=18$. Shmalo also obtains the scalar range in his shifted setting \cite{Shmalo}. The directed matrix fails for every $n\ge9$, as shown in Appendix~\ref{app:directed}, and the directed scalar test fails for every $n\ge19$ by Section~\ref{angular}. This last failure motivates the use of both directions of each pair in \eqref{zero}.

For the paired matrix, Lemma~\ref{integral} gives the positive range and Appendix~\ref{app:paired-obstruction} gives a negative direction at $n=32769$. The first failure of paired matrix positivity is unresolved.

The open scalar question is whether $V(r,s,\theta)>0$ for every $n\ge3$, every $0<r<s$ and every $\theta$. By \eqref{form}, this asks for positivity on the angular vectors $z_\theta$. A negative matrix direction need not be an angular vector, and a failure of matrix positivity gives neither a failure of the scalar inequality nor a nonregular solution of \eqref{equations}. Strict paired scalar positivity would give rigidity by Propositions~\ref{criterion} and~\ref{equalradii}.

\section{Sources in the testing disk}\label{elliptic}

Suppose $0<R\le1$. By Lemma~\ref{outer}, it suffices to show that $K(r,R,\theta)>0$ for $r<R$. At $r=R$ this function is $F_n$. The ratios in \eqref{K} extend the nonconstant Fourier modes of $F_n$ from the circle of radius $R$ to the disk it bounds. To control the sign of this extension, we use the powered distance itself: its radial modes solve a common differential equation. For the constant mode the corresponding radial polynomial is the zero-frequency coefficient
\[
 p_0(x)=\sum_{j=0}^{n-1}\binom{n-1}{j}^{\!2}x^j
\]
from the binomial expansion. We extend the constant mode using this polynomial and apply the minimum argument first. Restoring the constant term of the original test will give the strict lower bound.

\begin{theorem}\label{positive_extension}
Let $0<R\le1$ and let $h(\theta)=\sum_{k=-(n-1)}^{n-1}c_k\ee^{\ii k\theta}$ be real and nonnegative. For $0\le r\le R$,
\begin{equation}\label{extension}
 c_0+\sum_{k\ne0} c_k\frac{f_{|k|}(r)}{f_{|k|}(R)}\ee^{\ii k\theta}
 \ \ge\ \left(1-\frac{p_0(r^2)}{p_0(R^2)}\right)c_0 .
\end{equation}
The left side is strictly positive if $r<R$ and $h$ is not identically zero.
\end{theorem}
\begin{proof}
Let $\xi\in\T$ and put $d=|z-\xi|^2$, with $z$ now regarded as a vector in $\R^2$. Differentiation gives
\[
 \Delta d^{n-1}=4(n-1)^2d^{n-2},\qquad
 z\cdot\nabla d^{n-1}=2(n-1)(|z|^2-z\cdot\xi)d^{n-2}.
\]
Since $2(|z|^2-z\cdot\xi)=d+|z|^2-1$, the two derivatives satisfy
\begin{equation}\label{operator}
 \mathcal L(d^{n-1})=0,\qquad
 \mathcal L=(1-|z|^2)\Delta+4(n-1)z\cdot\nabla-4(n-1)^2.
\end{equation}
In complex dimension one, $(1-|z|^2)\mathcal L/4$ is the classical $(n-1,n-1)$-harmonic operator $\Delta_{n-1,n-1}$ in the normalization of Ahern, Bruna and Cascante \cite[Section~1.1]{ABC}. The identity holds for every $\xi\in\T$. Write $z=r\ee^{\ii\theta}$ and $\xi=\ee^{\ii\phi}$. The binomial expansion in Section~\ref{fourier}, with the role of the unit-circle variable now played by $\xi$, gives
\[
 |z-\xi|^{2n-2}=p_0(r^2)+
 2\sum_{k=1}^{n-1}(-1)^k f_k(r)\cos(k(\theta-\phi)).
\]
Since $\mathcal L$ acts on $z$ alone, each coefficient of $\ee^{\ii k\phi}$ also satisfies \eqref{operator}. This supplies the solutions $p_0(r^2)$ and $f_{|k|}(r)\ee^{\ii k\theta}$ for $0<|k|\le n-1$. They are polynomials in the Cartesian coordinates, since $r^{|k|}\ee^{\ii k\theta}$ is a power of $z$ or $\overline z$.

Normalize each solution by its radial value at $R$ to obtain
\[
 U(r,\theta)=c_0\frac{p_0(r^2)}{p_0(R^2)}
       +\sum_{k\ne0}c_k\frac{f_{|k|}(r)}{f_{|k|}(R)}\ee^{\ii k\theta}.
\]
This is a real polynomial with $\mathcal L U=0$ and boundary value $h$ at $r=R$. If $U$ had a negative value on the closed disk, it would attain a negative minimum at an interior point. There $\nabla U=0$ and $\Delta U\ge0$. Since $|z|<R\le1$, the coefficient of $\Delta U$ is positive, and $-4(n-1)^2U>0$. Hence $\mathcal L U>0$, a contradiction. The same interior argument works at $R=1$.

Thus $U\ge0$. Replacing $p_0(r^2)/p_0(R^2)$ by one in its constant term gives \eqref{extension}. If $r<R$, the difference is strictly positive whenever $h$ is nonzero, since $p_0$ is strictly increasing on $[0,\infty)$ and $c_0$ is the mean of the nonnegative function $h$.
\end{proof}

\begin{proof}[Proof of Theorem~\ref{disk}]
Take $h=F_n$ in \eqref{extension}. Its mean is one and the left side is $K(r,R,\theta)$, so the latter is strictly positive at every smaller radius, including zero. Lemma~\ref{outer} gives equality of the radii, and Proposition~\ref{equalradii} gives the regular polygon. The original disk and its center are recovered by the inverse similarity of Section~\ref{fourier}.
\end{proof}

For comparison with Shmalo's radial hypothesis, the same proof covers every solution of \eqref{equations} with $R>1$ for which each smaller radius satisfies $r_jR\le1$. Indeed, by \eqref{reciprocity}, for $0\le r\le1/R$,
\begin{equation}\label{reciprocal-disk}
 K(r,R,\theta)=1-R^{-2n+2}+R^{-2n+2}K(r,1/R,\theta)>0 .
\end{equation}
Here the last kernel is nonnegative by \eqref{extension}, including its boundary. Only the smaller radii occurring in the outermost sum need this bound. This is the unshifted case of \cite[Theorem~1.2(b)]{Shmalo}.

\appendix
\numberwithin{equation}{section}
\section{Reconstruction of the coefficient matrices}\label{app:framework}

Put $m=n-1$ in the recurrences below. Write $p_{k,j}=\binom{m}{j}\binom{m}{j+k}$ for the coefficients of $p_k$. Palindromicity gives $p_{k,j}=p_{k,d_k-j}$. Expanding \eqref{qs} in powers of $1+v$ and reversing the order of the coefficients gives
\begin{equation}\label{rawmodes}
 q_k(v)=\sum_{j=0}^{d_k}p_{k,j}(1+v)^{d_k-j},
 \qquad
 s_k(v)=\sum_{j=0}^{d_k}(d_k-2j)p_{k,j}(1+v)^{d_k-j}.
\end{equation}
Indeed, $2(1+v)\frac{d}{dv}-d_k$ multiplies the term of degree $d_k-j$ in $1+v$ by $d_k-2j$. Thus \eqref{qs} gives exactly the raw polynomials of the frozen verifier, including $q_m=1$ and $s_m=0$. The recurrences below evaluate the raw polynomials. The arithmetic estimates then justify the approximations in Section~\ref{cert:fourier}.

\subsection{Evaluation by recurrence}

The real and complex evaluators use the same recurrence. It works directly with the raw modes, without expanding the product polynomials.

\begin{lemma}[Recurrence used by the evaluators]\label{app:recurrence}
Starting with $(q_m,s_m)=(1,0)$ and the auxiliary $(q_{m+1},s_{m+1})=(0,0)$, one has for $k=m,\ldots,2$,
\begin{align}
 (m-k+1)q_{k-1}&=k(2+v)q_k+(m+k+1)(1+v)q_{k+1},\label{app:qr}\\
 (m-k+1)s_{k-1}&=k(2+v)s_k+(m+k+1)(1+v)s_{k+1}+kvq_k.\label{app:sr}
\end{align}
\end{lemma}
\begin{proof}
Set $w=1+v$ and $F(u)=(1+u)^m(1+wu)^m$. Then $(1+(1+w)u+wu^2)F'=m(1+w+2wu)F$. Equate coefficients of $u^{m-k}$ to get \eqref{app:qr}. Apply $2w\partial_v-(m-k+1)$ to both sides. For the first summand the extra coefficient is $k(2w-(1+w))=kv$, and for the second the extra terms cancel. This gives \eqref{app:sr}.
\end{proof}

The evaluator forms $Q(\rho)$ by multiplying the successive modes. It obtains $q'_k(\rho)$ and $q''_k(\rho)$ by differentiating \eqref{app:qr} once and twice.

\subsection{Validation of the quadrature bounds}\label{app:tails}

The positive dyadic $\rho$ and the proposed interval are used directly in the tests of Section~\ref{cert:fourier}. At either extreme degree the proposal uses an interior target for $\mu(\rho)$ so that $\rho$ is finite. The code checks that the requested degrees lie in the resulting window. From the computed $q_k,q'_k,q''_k$ at $\rho$, it encloses
\[
 \mu_k=\rho q'_k/q_k,\qquad
 \sigma_k^2=\mu_k+\rho^2q''_k/q_k-\mu_k^2,
\]
and sums these quantities to enclose $\mu$ and $\sigma^2$. It uses the lower endpoint of $\sigma^2$ minus the largest upper endpoint of the $\sigma_k^2$ in \eqref{cert:freq}.

With $S=2^{40}$, the Arb replay requires the certain comparisons $NS E_{\mathrm{alias}}<1/4$ and $NS E_{\mathrm{omit}}<1/4$ for the chosen $\lambda>0$, grid size $N$ and truncation index $J$. It can enlarge the grid until the alias comparison holds, and retain more nodes, up to the full grid, to meet the omission bound. The two bounds contribute less than $1/2$ in units of $1/S$ for the unnormalized sum. The denominator is tested after including the rounding error.

\subsection{From node values to enclosed matrix entries}\label{app:rounding}

The Arb replay applies \eqref{app:qr} and \eqref{app:sr} at $\rho\zeta^j$ in complex ball arithmetic. For each mode divide the resulting balls by $q_k(\rho)$ and $m q_k(\rho)$ respectively. The denominator is strictly positive mathematically. A balanced product gives $\widehat Q$, and replacing one normalized factor by $s_k(\rho z)/(m q_k(\rho))$ gives $\widehat P_k$. To leave out one mode the code divides this product by the normalized mode only if the modulus of its ball has a strictly positive lower bound. Otherwise it multiplies the complementary list directly, taking an empty product as one. Either procedure encloses the same complex number, including when a sampled mode vanishes.

The real and imaginary parts of the unit phases are enclosed by Arb evaluations of sine and cosine at rational multiples of $\pi$. The midpoint of a real ball containing $a$ proposes an integer $v$. The code checks $|Sa-v|<1$ for the entire ball. Only that inequality is needed. The same check applies to the real weights $2\cos(2\pi j\ell/N),2\sin(2\pi j\ell/N)$. The exponent $j\ell$ is reduced modulo $N$. The largest possible degree is below $2^{18}$ over the certified range, and the phase grid used when $J>0$ has $N\le32768$. Thus the phase-index products are safe in signed 64 bits.

Each positive node below Nyquist contributes a dot product of $(2\cos,2\sin)$ with $(\Re \widehat F,\Im \widehat F)$. The sign of the sine is positive because the projection takes the real part after multiplication by $\zeta^{-j\ell}$. Node zero uses weight one on its real part. At Nyquist, when retained, the weight is exactly $(-1)^\ell$ on the real component and zero on the imaginary component. Let $\kappa=1+2J$, allowing the zero weight in this count.

\begin{lemma}[Absolute error in a reconstructed coefficient]\label{app:dot}
For $F\in\{Q,P_1,\ldots,P_m\}$, let $H_\ell(F)$ be the integer returned for the dot product. On the Arb path,
\[
 |H_\ell(F)-S T_\ell^{(J)}(F)|<5\kappa+1,\qquad
 |H_\ell(F)-NS\widehat F_\ell|\le e,\qquad e=5\kappa+2 .
\]
\end{lemma}
\begin{proof}
In one term let $a$ be the exact phase weight and $c$ the exact node component, so $|a|\le2$, $|c|\le1$. The latter holds because all coefficients of $\widehat F$ are nonnegative and sum to at most one. If $A,C$ are the two rounded integers, then
\[
 \left|AC/S-Sac\right|
 \le |A-Sa|\,|c|+(|a|+1/S)|C-Sc| <4 .
\]
Hence $\kappa$ terms cost less than $4\kappa$ units.

The scaled integer product is evaluated with $b=2^{20}$ and $S=b^2$. Write $A=bh+r$, $C=bg+s$ by floor division, with $0\le r,s<b$, even for negative inputs. Summing over dot coordinates, the integer dot product returns
\[
 H=\sum hg+\left\lfloor(\sum hs+\sum rg)/b\right\rfloor.
\]
The difference $\sum AC/S-H$ lies in $[0,1+\kappa)$ by the cross-term floor and the omitted $\sum rs/S$. Since the exact dot product is $T_\ell^{(J)}(F)$, adding these two numerical errors proves the first inequality. The validated bound from Appendix~\ref{app:tails} adds less than $1/2$ in the same units, which gives the second inequality.

For the partial sums the code checks $|h|\le 2b+1$, $|g|\le b+1$. Each of $hg,hs,rg$ has magnitude at most $(2b+1)(b+1)<3b^2$ for this $b$. The combined cross term, its floor division and the addition of the high-high term lie inside $12\kappa b^2$, which is checked below $2^{63}-1$. The absolute values in the digit guards are taken after division by $b$ of representable operands. The operands themselves are bounded directly by their mathematical quantization checks. The replay sets the integer matrix-product branch. The optional binary64 digit multiplication is unnecessary.
\end{proof}

In production a native evaluator supplied larger component error allowances and used $e=(5+2\epsilon)\kappa+2$ with $\epsilon$ extra last-place units. Indeed the single-term bound above becomes $<4+2\epsilon$ when $|C-Sc|<1+\epsilon$ and $1+\epsilon<S$. The Arb replay uses $\epsilon=0$ at every node. Lemma~\ref{app:dot} uses the Arb rounding checks.

\begin{lemma}[Row centers]\label{app:centers}
Let $W=2^{32}$ and suppose $H_\ell(Q)>e$. Put
\[
 R_{k,\ell}=\left\lfloor\frac{WH_\ell(P_k)}{H_\ell(Q)}\right\rfloor,\qquad
 \eta_\ell=1+\left\lceil\frac{2eW}{H_\ell(Q)}\right\rceil .
\]
Then $|R_{k,\ell}-Wa_{k,\ell}|\le\eta_\ell$ for all $1\le k\le m$.
\end{lemma}
\begin{proof}
Apply Lemma~\ref{cert:entries} with $Y_\ell(F)=H_\ell(F)/S$ and $\delta=e/S$. The given $R_{k,\ell}$ and $\eta_\ell$ are exactly its floor and ceiling formulas at scale $W$. Thus the center and its enclosure radius are given by
\[
 W\widetilde A_\ell=\Toep(W,R_{1,\ell},\ldots,R_{m,\ell}),\qquad
 \widetilde a_{k,\ell}=R_{k,\ell}/W,\qquad \varepsilon_\ell=\eta_\ell/W .
\]

The verifier forms the floor without multiplying a large numerator by $W$. Start with $H_\ell(P_k)=H_\ell(Q)q+r$, $0\le r<H_\ell(Q)$. Replace $q$ by $256q+\lfloor256r/H_\ell(Q)\rfloor$ and $r$ by $256r\bmod H_\ell(Q)$ four times. Induction gives the floor of $256^j H_\ell(P_k)/H_\ell(Q)$ after $j$ steps. The guard $256\max_\ell H_\ell(Q)<2^{63}-1$ bounds the scaled remainders. The starting $|q|\le2$ is checked. Indeed, $|H_\ell(P_k)/H_\ell(Q)-a_{k,\ell}|\le2e/H_\ell(Q)<2$, so the starting quotient cannot equal the least signed integer. The subsequent quotients have magnitude at most $3\cdot256^4$. Finally the check $2eW+\max_\ell H_\ell(Q)<2^{63}-1$ protects the integer ceiling. Thus the radii enclose the true normalized entries without an assumption that centers are exact floors of those entries.
\end{proof}

\section{Positive definiteness and verification}\label{app:chords}

Use $m=n-1$ and the scale $W=2^{32}$ of Lemma~\ref{app:centers}. A block certificate specifies ranges of degrees and the endpoint degrees at which lower eigenvalue bounds must be obtained. For each such endpoint the reference replay reconstructs the center and proves a margin on it. It then tests the discrepancy from the segment between these centers at every degree in the range.

\subsection{Integer Gram margins and interval tests}

To apply the tests of Section~\ref{cert:positive}, the verifier uses the scaled center $W\widetilde A_\ell$ and the integer radius $\eta_\ell=W\varepsilon_\ell$ from Lemma~\ref{app:centers}.

\begin{lemma}[Integer anchor margin]\label{app:gram}
Set $g=2^{21}$, $f=g^2/W=2^{10}$. For any integer $n\times n$ matrix $G$, form
\[
 E=f(W\widetilde A_\ell)-GG^T,\qquad
 u=\min_i\big(2E_{ii}-\sum_j|E_{ij}|\big).
\]
If $u>0$, the integer $L_\ell=\lfloor u/f\rfloor$ is a lower bound for $\lambda_{\min}(W\widetilde A_\ell)$.
\end{lemma}
\begin{proof}
The residual for $\widetilde A_\ell$ with factor $G/g$ is $\widetilde A_\ell-(G/g)(G/g)^T=E/g^2$. Lemma~\ref{cert:gram} gives $\lambda_{\min}(\widetilde A_\ell)\ge u/g^2$. Multiplying by $W$ and rounding down gives $L_\ell$. In the test of Lemma~\ref{cert:interval}, a positive $L_\ell$ gives the margin $\gamma_\ell=L_\ell/W$.
\end{proof}

An eigenvalue estimate and shifted Cholesky factors propose $G$. The verifier uses only strictly positive margins. A finite proposed factor is checked entrywise between $-1.5$ and $1.5$ \emph{before} scaling, rounding, and converting. The resulting integer entries must satisfy $-g\le G_{ij}\le g$ by two signed comparisons. The shifts are bounded by $W$ and used only to produce the proposal. The integer factor from a proposal is used in Lemma~\ref{app:gram} with the unshifted center.

For clarity, let $I_{\max}=2^{63}-1$. The input bounds are the exact main diagonal $W$ and $|R_{k,\ell}|\le W+128$, with the latter checked on both sides. Then $|f(W\widetilde A_\ell)_{ij}|<2g^2$, and every partial sum of the integer Gram product is bounded by $ng^2$. Thus $|E_{ij}|<(n+2)g^2$. The absolute row sum is below $n(n+2)g^2$. The difference of that sum from the doubled diagonal has magnitude below $(n+2)^2g^2$. The guard $4n(n+3)g^2<I_{\max}$ dominates these bounds for $n\ge3$, including the evaluation of intermediate products and reductions. Consequently no absolute value in the residual test encounters the least signed integer. The Gram product in both replays uses integer multiplication. For a proved positive $L_\ell$, also $L_\ell\le W$ since the smallest eigenvalue is no greater than any diagonal entry.

\begin{lemma}[Integer interval test]\label{app:chord}
Let $a<b$ be indices in a block, put $d=b-a$, and suppose $L_a,L_b$ are positive lower bounds for the smallest eigenvalues of $W\widetilde A_a$ and $W\widetilde A_b$. For each $a\le\ell\le b$ put $i=\ell-a$ and
\[
 \Delta_{k,\ell}=d R_{k,\ell}-(d-i)R_{k,a}-iR_{k,b}.
\]
Then $A_\ell\succ0$ throughout the interval whenever, for every such $\ell$,
\begin{equation}\label{app:test}
 2\sum_{k=1}^m|\Delta_{k,\ell}|+2md\eta_\ell < (d-i)L_a+iL_b .
\end{equation}
For $a=b$ it suffices that $2m\eta_a<L_a$.
\end{lemma}
\begin{proof}
In Lemma~\ref{cert:interval}, take $\lambda=i/d$, $\gamma_a=L_a/W$ and $\gamma_b=L_b/W$. The entrywise discrepancy is $e_{k,\ell}=\Delta_{k,\ell}/(dW)$. Multiplying \eqref{cert:intervaltest} by $dW$ gives \eqref{app:test}. Multiplying the singleton inequality by $W$ gives its integer form.
\end{proof}

For a block of $c$ rows the code checks $0\le\eta_\ell\le W$ and $8cn(W+128)<I_{\max}$. With $B=W+128$, each $|\Delta_{k,\ell}|\le 2dB$. The same bound holds while subtracting the two terms successively. The left side is at most $4mdB+2mdW\le6cnB$, and the right side is at most $dW$. These bounds justify NumPy's fixed-width vector operations. The proof covers near-singular cases: a failed comparison does not count as evidence of a negative eigenvalue. The search subdivides such intervals and records an unresolved singleton if necessary. Coverage of all rows with strictly accepted leaves and no unresolved singleton is required.

\subsection{Degree indexing and coverage}\label{app:records}

At degree $\ell$, column zero of the dot-product array stores $H_\ell(Q)$ and column $k\ge1$ stores $H_\ell(P_k)$, all at scale $S=2^{40}$. The center array stores $W$ and $R_{k,\ell}$ in the corresponding columns. The radii $\eta_\ell$ and certified center margins $L_\ell$ use the same scale $W=2^{32}$ as the centers.

The blocks are $[a,\min(a+4095,D)]$ with $a=0,4096,\ldots\le D$. Each receipt records its block, ordered window slices, anchor positions and margins, and the accepted intervals and singletons. It also binds the center and radius digests to the parameters and code. A slice must lie within its window and block. The first starts at the block start, each subsequent slice starts at the successor of the previous last degree, and the last ends at the block end. The ancillary script \code{check\_window\_indices.py} checks this order and coverage in all 130,723 recorded slices.

For each recorded target the replay recomputes the window, checks that it contains the requested slice, and indexes the slice relative to the new window start. It concatenates these inclusive slices and checks their total length. Anchor and interval indices are relative to the block start. The replay verifies endpoint membership, proves the anchor margins using Lemma~\ref{app:gram}, and applies Lemma~\ref{app:chord} to every reported interval and singleton. Adjacent intervals may share an endpoint. Their union with the accepted singletons must cover the block, with no unresolved degree. The partition covers every degree of each certified dimension. The total count is also $\sum_{m=2}^{605}(1+\binom m2)=604+\binom{606}{3}=36{,}908{,}024$.

\paragraph{Scope of the replays.}
The same-backend replay matched the center and radius digests, reproduced all 26,998 anchor margins and confirmed every recorded interval and singleton. The Arb replay recomputed the node values in complex ball arithmetic and certified lower bounds on its own centers using the associated radii. Every recorded interval and singleton passed with those bounds in all 604 dimensions. The proof uses these Arb enclosures and their integer tests.

The replays share the mode identities, window validation, tail bounds, phase and integer dot-product code, center and radius conversion, Gram tests and interval tests. The Arb node evaluator is independently implemented. A separate standard-library reconciliation checks identifiers, seals and coverage of the stored records. Positivity follows from the recomputed enclosures and acceptance inequalities.

\subsection{Reproduction and arithmetic dependencies}\label{app:reproduction}

The ancillary script \code{exact\_small.py} expands the raw binomial modes and checks positivity by rational Schur complements. Run \code{python3 -B exact\_small.py 4} for the four-point case. Dividing each raw row by its diagonal entry gives the first row of the corresponding $A_\ell$ in Example~\ref{four}. The other scripts check receipt indexing, the two directed positivity ranges in Appendix~\ref{app:directed}, and the explicit obstructions in Section~\ref{angular} and Appendix~\ref{app:paired-obstruction}.

The computational package \cite{archive} is the public derivative of the November~27 freeze. Its correspondence manifest identifies the retained verifier, sealed receipts, both sets of replay reports, and the exact witness vectors and checkers. The version-specific DOI is \href{https://doi.org/10.5281/zenodo.25012929}{10.5281/zenodo.25012929}. The file is \code{nr-paired-coefficient-certificates-v1.0.0.tar.gz}, with SHA-256
\begin{center}
\small\ttfamily
850cc7ce0e8cf5ca68300fe8e62c0bdd01119fe12660a12b2dc1237083fe6815
\end{center}

Run \code{./verify\_integrity.sh} from the extracted package root with Python~3.8 or later. It checks the file hashes, reconciles the production and replay records, and recomputes both exact $n=607$ obstructions with the Python standard library. Success is reported as \code{PACKAGE VERIFIED}. For the positive certificates this checks the integrity and coverage of the recorded evidence. Rigorous replay reconstructs the matrices and repeats the integer acceptance tests.

For rigorous replay, use Python~3.9 with NumPy~2.0.2 and python-flint~0.6.0. The package README gives the following commands from the extracted root.
\begin{verbatim}
python3.9 -m venv .venv
.venv/bin/python -m pip install -r requirements.txt
PYTHON="$PWD/.venv/bin/python" ./replay_check.sh arb out_selected \
    3 4 50 100 250 400 588 605 606
PYTHON="$PWD/.venv/bin/python" ./replay_check.sh arb out_full all
\end{verbatim}
The first replay checks nine selected dimensions. The second checks all 604. A successful dimension reports \code{REPLAY\_CONFIRMED}. Leave the supplied native binary in place to preserve the code identity. The Arb replay evaluates the nodes without loading it. The README also documents the optional same-backend replay and direct invocation of the witness checkers. The package wrappers disable the decimal digit limit for converting the large witness integers.

For the positive proof we trust CPython integer and indexing semantics, NumPy's signed 64-bit integer operations within the proved envelopes, and python-flint's Arb/Acb enclosure and certain-comparison semantics \cite{Arb}. Hash functions bind archived objects to the evidence described here. Binary floating point, LAPACK and Accelerate guide window and factor proposals. Acceptance of the reference calculation uses certified balls and bounded integers. A further implementation independent of the shared reconstruction and acceptance code, and reproduction on different hardware, remain possible checks. Neither is part of the recorded evidence.

\section{Certificates for the matrix obstructions}\label{app:negative}

Throughout this appendix $m=n-1$. We give exact certificates for the two strict obstructions in Theorem~\ref{firstfailure} and for an obstruction to the paired matrix criterion.

For an integer vector $c=(c_0,\ldots,c_m)$ define $w_0=\|c\|^2$, $w_k=2\sum_{i=0}^{m-k}c_i c_{i+k}$ for $k>0$. The form of any real symmetric Toeplitz matrix on $c$ is the dot product of its first row and $w$. For $n=607$ the archive contains two nonzero vectors, one for the generator and one for the coefficient.

\subsection{The rational generator at \texorpdfstring{$n=607$}{n = 607}}
For rational evaluation it is convenient to use $x=\ee^{-2y}$. By reciprocity, $h_k(y)=\ee^{(m-k)y}p_k(x)$, and hence
\begin{equation}\label{inverseformula}
 b_k(y)=m-k-\frac{2xp_k'(x)}{p_k(x)},\qquad x=\ee^{-2y}.
\end{equation}
At $x=a/b=221/730$, the exact off-diagonal entry is
\[
 b_k(y)=\frac{\sum_{j=0}^{d_k} (d_k-2j)p_{k,j}a^j b^{d_k-j}}
                    {\sum_{j=0}^{d_k} p_{k,j}a^j b^{d_k-j}}=\frac{u_k}{v_k}.
\]
Each denominator is positive. The program \code{check\_witness.py} recomputes these sums from binomial coefficients. Starting at $2^{256}mw_0$, it adds $\lceil2^{256}w_ku_k/v_k\rceil$ for each $k>0$, with the ceiling taken \emph{after} multiplication by the signed weight. The resulting upper bound for the scaled quadratic form is a negative integer. The final archive reran this standard-library check with the vector in \code{results/generator\_witness\_n607.json}. This verifies the generator obstruction directly. The next two subsections identify a specific coefficient with a negative form by applying two methods to the same coefficient witness.

\subsection{Direct extraction of a negative coefficient}
For the coefficient witness $c$, the scalar polynomial of the cleared matrix is
\[
 F_c(v)=m\left(w_0Q(v)+\sum_{k=1}^m w_k P_k(v)\right)
       =\sum_{\ell=0}^{D}(c^T C_\ell^{(607)}c)v^\ell .
\]
The coefficient at $\ell=88240$ is tested by two methods on the same vector. The product tree in \code{phase2b/cert\_form.py} adds the fractions $w_k s_k/q_k$ and then includes the diagonal term. At the leaves each raw pair $(q_k,s_k)$ is divided by its positive common integer content $\chi_k$. With no further cancellations, the scalar polynomial at the root is $F_c/\prod_k\chi_k$. This common positive factor preserves the sign of the raw coefficient, and \eqref{app:target} transfers that sign to $c^TA_\ell c$. The archived Arb evaluations at 192 bits and at 256 bits with the leaf order reversed each enclose the coefficient in a ball strictly below zero. They use the same ball library. The following integer verification is independently implemented.

\subsection{An integer verification of the quantitative bound}
The quantitative certificate bounds $c^TA_\ell c/\|c\|^2$ by enclosing the coefficients of $\widehat Q$ and $\widehat P_k$ through the retained sums in \eqref{cert:retained}. This calculation uses integer arithmetic throughout. The program \code{astra\_v1/integer\_witness.py} uses $m=606$, $\ell=88240$, $\rho=23/10$, $N=4096$, $J=80$, and common fixed-point scale $U=2^{96}$. This calculation has no dependency on the native library or on Arb.

For $\rho=a/b$, multiply $q_k,\rho q'_k,\rho^2q''_k$ at $\rho$ by $b^{d_k}$. The three numbers are integers by the integral coefficients, and \eqref{app:qr} and its differentiated forms compute them by exact divisions. More explicitly the two coefficients for the homogeneous recurrence are $k(2b+a)$ and $(m+k+1)b(b+a)$. The extra terms from one logarithmically scaled ordinary derivative have coefficients $ka$ and $(m+k+1)ab$, applied to the undifferentiated modes. For the second ordinary derivative they apply to the first derivative states with factor two. Write $\mu_k=\rho q_k^\prime(\rho)/q_k(\rho)$ and evaluate $\mu,\sigma^2,\sigma_k^2$ at $\rho$. Floors of the $U\mu_k$ enclose $U\mu$ between their sum and that sum plus $m$. Likewise $\sum\lfloor U\sigma_k^2\rfloor-\max\lfloor U\sigma_k^2\rfloor-1$ is a lower bound for $U(\sigma^2-\max \sigma_k^2)$.

For the alias bound in this witness, set
\[
 f(s)=\log\widehat Q(\ee^s)-s\mu .
\]
We have $f(0)=f'(0)=0$, and \eqref{cert:logderiv} gives $f''(s)=\sigma^2(\rho\ee^s)\le D/4$, since each summand is at most $1/4$. Hence $f(s)\le Ds^2/8$. By the same coefficient weighting as in Lemma~\ref{cert:grid}, either sum of coefficients of $\widehat Q$ at distance at least $\delta$ to one side of $\mu$ is at most $\exp(Ds^2/8-|s|\delta)$. Taking $|s|=4\delta/D$ gives $\exp(-2\delta^2/D)$. The code checks $\delta=N-|\ell-\mu|>0$ and $2\delta^2/D\ge86$ with an integer lower bound for this distance. It also checks $8(\sigma^2-\max_k\sigma_k^2)(J+1)^2/N^2\ge86$. The latter uses $\sin(\pi j/N)\ge2j/N$ on the positive half-grid in \eqref{cert:freq}. Thus each alias tail and the uniform bound for each omitted node are at most $2^{-86}$, since $\ee>2$.

At the positive scale $\rho$, set $L=(m-k+1)q_{k-1}(\rho)$ and
\[
 (\alpha,\beta,\gamma,\delta')=
 \big(2kq_k,\ k\rho q_k,\ (m+k+1)q_{k+1},\
       (m+k+1)\rho q_{k+1}\big)/L ,
\]
where the modes on the right are at $\rho$. All four coefficients are nonnegative with sum one. The normalized node states are $\mathcal Q_k=q_k(\rho z)/q_k(\rho)$, $\mathcal S_k=s_k(\rho z)/(m q_k(\rho))$ with zero auxiliary states at $m+1$. Put $A=\alpha+\beta z$, $B=\gamma+\delta' z$, $T=(\beta/m)z$. The recurrence for the two states has right sides $A\mathcal Q_k+B\mathcal Q_{k+1}$ and $A\mathcal S_k+B\mathcal S_{k+1}+T\mathcal Q_k$, respectively. This follows by dividing \eqref{app:qr}--\eqref{app:sr} by the real normalizers. On the unit circle $|A|+|B|\le1$ and $|T|\le1/m$. The exact states and partial products used below have modulus at most one by coefficientwise domination.

To enclose phases with integers, the checker begins at $\pi/2$, applies the positive half-angle square roots down to $2\pi/N$ and multiplies outward-rounded complex rectangles to enclose all powers of the primitive phase. At scale $2^{200}$ each square-root endpoint uses an integer square root, rounded down for a lower endpoint and up with a spare unit for an upper endpoint. Products take the four endpoint products with floor and ceiling division. Narrowing a component to scale $U$ requires a check against both endpoints within one last-place unit. Thus the method encloses the exact phases before rounding. A consistency check at the full revolution is additional.

We include the roundoff argument since this quantitative certificate is independent of the older negative-ball test. Measure errors in units of $1/U$. Each real weight (including $\beta/m$) and each phase component is within one unit. The norm error in a complex multiplication is less than two units from its two floors. For the computed $A,B,T$ this gives error at most eight units each: for a product of a rounded weight with a rounded phase, use weight error at most one times unit modulus, plus rounded weight of magnitude at most $1+1/U$ times phase error $\sqrt2$, plus two product units and, where applicable, one real summand unit. All computed states and prefix/suffix products used in propagation have modulus at most two, checked by their squared norms.

Propagate state errors using exact coefficients on preceding errors and coefficient errors on computed states. The local addition to the maximum preceding $\mathcal Q$ error is at most $2\cdot8\cdot2+2\cdot2=36$. The exact two-coefficient norm sum is at most one. The uniform $\mathcal Q$ error is thus at most $40m$. For $\mathcal S$ the corresponding local error is at most $3\cdot8\cdot2+3\cdot2=54$, plus $40m/m$ from the $\mathcal Q$ input. It follows that its error is at most $100m$. Each prefix or suffix product adds at most $2\cdot40m+2$ per factor by propagation with the true factor of modulus at most one. Combining prefix, numerator and suffix adds at most the prefix error, twice the numerator error, twice the suffix error, and four units. Altogether $400(m+1)^2$ units bound the node error, also for the full denominator product.

The projection onto a rounded phase adds at most eight further units to the node error (unit phase modulus for propagation, computed norm at most two, one final floor). Counting conjugate multiplicities gives at most $N$ such terms. For each fixed-point center $H_\ell(F)$ at scale $U$ the code therefore uses
\[
 E=N\big(1000n^2+8+3U2^{-86}\big),\qquad |H_\ell(F)-NU\widehat F_\ell|\le E .
\]
It checks $H_\ell(Q)>E$ and $w_0H_\ell(Q)+\sum_{k=1}^m w_k H_\ell(P_k)+E\sum_{k=0}^m |w_k|<0$. Since the numerator upper bound is negative, division by the \emph{upper} denominator bound $w_0(H_\ell(Q)+E)$ gives
\[
 \frac{c^TA_\ell c}{\|c\|^2}
 \le -\frac{25887056903742261012641034472151587205696977}
 {69592473094645503758636477175400471924288635998}.
\]
The positive diagonal and this sign imply indefiniteness. A failure to certify a row of the positive pipeline would not have implied this sign. The integer checker uses only the Python standard library and imports no project module from the positive verifier. It implements the same mode identities independently within the same research project. The older direct polynomial construction provides a different route to the sign.

\subsection{An obstruction for the paired matrix}\label{app:paired-obstruction}

Let $m=32768$, $r=2$ and $s=2(1+10^{-12})$. Take $c$ to be the vector supported on four blocks of $3277$ consecutive indices starting at $0,6554,22938,29492$, with entries $-2,3,-3,2$ on the blocks, respectively. This vector has coordinate sum zero and $\|c\|_1=32770$. Put $B=B_m(\log2)$ and write $B^{\circ2}$ for its entrywise square. The ancillary checker \code{verify\_obstructions.py} gives the exact upper bound
\begin{equation}\label{paired-witness-bound}
 c^T B^{\circ2}c<-49{,}937{,}000{,}000{,}000 .
\end{equation}

For this check the off-diagonal entry of $B$ at lag $k$ is $s_k(3)/q_k(3)$ by \eqref{qs}, since $\ee^{2\log2}-1=3$. The checker evaluates these integer pairs by \eqref{app:qr}--\eqref{app:sr} at $v=3$, checking exact divisibility at each step. With block starts $u_i$ and block amplitudes $a_i$, the lag weight before the off-diagonal factor of two is
\[
 \sum_{i,j}a_i a_j\max(0,3277-|u_j-u_i-k|).
\]
This is the overlap count for the shifted blocks. By integer division the checker brackets each off-diagonal quotient between successive multiples of $10^{-12}$. The endpoints are nonnegative since $h_k$ is an even sum of exponentials with positive coefficients. To bound the quadratic form above, the checker uses the square of the upper endpoint for positive weights and the square of the lower endpoint for negative weights. It uses the exact diagonal $m^2$. Summation gives \eqref{paired-witness-bound}.

To pass from this bound to the paired matrix, let $\epsilon=\log(s/r)$, so $0<\epsilon<10^{-12}$. In each off-diagonal hyperbolic cosine of $M(r,s)$ write $\delta=\log h_k(\log2+\epsilon)-\log h_k(\log2)$ and $b=b_k(\log2)$. The first and second derivatives of $\log h_k$ are the mean and variance of the exponents in its positive exponential sum, under their normalized weights. Those exponents lie in $[-m,m]$, so $|\delta|,|b\epsilon|\le m\epsilon$ and $|\delta-b\epsilon|\le m^2\epsilon^2/2$. These bounds also hold on the diagonal with $\delta=m\epsilon$ and $b=m$. Since $m\epsilon<1$, Taylor's theorem and $\cosh(1)<2$ give
\[
 \left|\cosh\delta-1-(b\epsilon)^2/2\right|
 \le m^3\epsilon^3/2+(m\epsilon)^4/12<m^3\epsilon^3 .
\]
Thus $M(r,s)=J+\epsilon^2 B^{\circ2}/2+E$ with $|c^TEc|\le\|c\|_1^2m^3\epsilon^3$. Here $c^TJc=0$, and $\|c\|_1^2m^3\epsilon<33000^5\cdot10^{-12}<49{,}937{,}000{,}000{,}000/2$. Equation \eqref{paired-witness-bound} gives $c^TM(r,s)c<0$. The diagonal is positive, so $M(r,s)$ is indefinite.

\subsection{The directed thresholds}\label{app:directed}

The two directed positivity ranges in Section~\ref{limits} can be verified with the Python standard library by running \code{python3 -B verify\_general.py} from the ancillary directory. We give the polynomial reductions that justify these exact checks.

\paragraph{Directed matrix.}
Set $\lambda_0(x)=0$ and $\lambda_k(x)=k+2xp'_k(x)/p_k(x)$ for $k>0$. Let $H(x)$ be the Toeplitz matrix with these lags, and let $U$ have columns $e_{j-1}-e_j$ for $1\le j\le m$, where $e_j$ are the coordinate vectors. To test $-H(x)$ on the orthogonal complement of the constant vector, clear denominators in $U^T(-H(x))U$ by multiplying by $P(x)=\prod_{k=1}^m p_k(x)$. The resulting Toeplitz polynomial has diagonal $2P\lambda_1$ and lag $j>0$ equal to $P(\lambda_{j-1}-2\lambda_j+\lambda_{j+1})$. For $3\le n\le8$, fraction-free elimination verifies that all leading minors of each of its $62$ coefficient matrices are positive.

For $0<r<R$, the matrix $L=-\int_r^R H(u^2)\,du/u$ is therefore positive on the orthogonal complement of the constant vector. Adding $aJ$ for sufficiently large $a$ makes it positive definite by the Schur complement, where $J$ is the all-ones matrix. Entrywise integration gives $T(r,R)=\ee^{-a}\exp^\circ(L+aJ)$. This is positive definite by the Schur product theorem, since the entrywise exponential series has a positive definite linear term and positive semidefinite remaining terms. At $r=0$ we have $T(0,R)=I$.

As $x\to\infty$, $\lambda_k(x)\to2m-k$ for $k>0$. The limiting compression $U^T(-H(\infty))U$ is tridiagonal with diagonal $4m-2$ and adjacent entries $-2m$. The sine vector with entries $\sin(\pi j/n)$, $1\le j\le m$, has eigenvalue $4m(1-\cos(\pi/n))-2$. This is negative for $n\ge9$ because $1-\cos t\le t^2/2$ and $m\pi^2/n^2<1$ there. Choose a sufficiently large finite $R$ so the same direction still has negative form. Its image under $U$ has coordinate sum zero. On that image the expansion $T(R\ee^{-\epsilon},R)=J-\epsilon H(R^2)+O(\epsilon^2)$ has negative form for small $\epsilon>0$.

\paragraph{Directed scalar test.}
Put $t=r/R=(1+u)^{-1}$, $x=R^2$, and choose $L=2n-3$ for $3\le n\le13$ and $L=56,60,64,136,288$ for $n=14,\ldots,18$, respectively. Expand $nP(x)(1+u)^L K(tR,R,\theta)$ in powers $x^d u^b$. For $b=0$ the coefficient is $n[x^d]P\,F_n(\theta)$. For $b>0$, its constant Fourier coefficient is $c=n\binom{L}{b}[x^d]P$, and its coefficient of $\cos(k\theta)$ is
\[
 2(n-k)[x^d]\frac{P(x)}{p_k(x)}
           \sum_j p_{k,j}\binom{L-k-2j}{b}x^j ,
\]
where a binomial coefficient is zero if its lower index exceeds its upper index. Subtract $c/(100L)$ from the constant coefficient. The checker certifies positivity of the resulting $77{,}931$ polynomials for $-1\le z=\cos\theta\le1$, using the triangle inequality or positive Bernstein coefficients after dyadic bisection. It converts the Chebyshev modes using
\[
 \cos(k\theta)=\sum_{j=0}^k(-1)^{k-j}\binom{2k}{2j}w^j(1-w)^{k-j},
 \qquad w=(1+\cos\theta)/2 .
\]
Degree elevation multiplies each term by $(w+(1-w))^{m-k}$. Both checks allow division of each $p_k$ by its positive content, which only rescales the cleared polynomials by a common positive factor. Summing the coefficient bounds gives $K\ge t^L F_n(\theta)+(1-t^L)/(100L)>0$ for $0<t<1$, and $K=1$ for $t=0$. Section~\ref{angular} proves failure for every $n\ge19$.

\newpage
\section*{Data and code availability}
The verification programs, certificates and replay instructions are available on Zenodo, version~1.0.0 \cite{archive}, at \href{https://doi.org/10.5281/zenodo.25012929}{doi:10.5281/zenodo.25012929}. Appendix~\ref{app:reproduction} gives the archive filename and SHA-256, reproduction commands and arithmetic dependencies. The ancillary files contain checks for the four-point example, receipt indexing, the directed positivity ranges, and the directed and paired matrix examples.

\section*{Acknowledgements}
The author thanks N.~Bosuwan for introducing him to the problem. The author is supported by the Centre of Excellence in Mathematics, the Commission on Higher Education, Thailand.

\section*{Generative AI disclosure}
The author initiated the investigation and developed the mathematical approach with the assistance of ChatGPT (OpenAI) and Claude (Anthropic). Both tools contributed substantially to the discovery and development of the proofs, including the reduction to matrix positivity, and to the development, refinement and auditing of the computational verification software. They also assisted with checking mathematical arguments and preparing the manuscript. The author takes responsibility for the mathematical results, computational verification and final presentation.


\begin{thebibliography}{19}
\bibitem{Stolarsky} K.~B. Stolarsky, The sum of the distances to certain pointsets on the unit circle, \emph{Pacific J. Math.} \textbf{59} (1975), 241--251. \href{https://doi.org/10.2140/pjm.1975.59.241}{doi:10.2140/pjm.1975.59.241}.
\bibitem{HKS} D.~P. Hardin, A.~P. Kendall and E.~B. Saff, Polarization optimality of equally spaced points on the circle for discrete potentials, \emph{Discrete Comput. Geom.} \textbf{50} (2013), 236--243. \href{https://doi.org/10.1007/s00454-013-9502-4}{doi:10.1007/s00454-013-9502-4}.
\bibitem{CK} H.~Cohn and A.~Kumar, Universally optimal distribution of points on spheres, \emph{J. Amer. Math. Soc.} \textbf{20} (2007), 99--148. \href{https://doi.org/10.1090/S0894-0347-06-00546-7}{doi:10.1090/S0894-0347-06-00546-7}.
\bibitem{Saff} E.~B. Saff, Logarithmic potential theory with applications to approximation theory, \emph{Surv. Approx. Theory} \textbf{5} (2010), 165--200. \href{https://arxiv.org/abs/1010.3760}{arXiv:1010.3760}.
\bibitem{BR} N.~Bosuwan and P.~Ruengrot, Constant Riesz potentials on a circle in a plane with an application to polarization optimality problems, \emph{ScienceAsia} \textbf{43} (2017), 267--274. \href{https://doi.org/10.2306/scienceasia1513-1874.2017.43.267}{doi:10.2306/scienceasia1513-1874.2017.43.267}.
\bibitem{NR11} N.~Nikolov and R.~Rafailov, On the sum of powered distances to certain sets of points on the circle, \emph{Pacific J. Math.} \textbf{253} (2011), 157--168. \href{https://doi.org/10.2140/pjm.2011.253.157}{doi:10.2140/pjm.2011.253.157}.
\bibitem{NR13} N.~Nikolov and R.~Rafailov, On extremums of sums of powered distances to a finite set of points, \emph{Geom. Dedicata} \textbf{167} (2013), 69--89. \href{https://doi.org/10.1007/s10711-012-9804-3}{doi:10.1007/s10711-012-9804-3}. Preprint \href{https://arxiv.org/abs/1211.2975}{arXiv:1211.2975}.
\bibitem{Bos20} N.~Bosuwan, Constant generalized Riesz potential functions and polarization optimality problems, \emph{Thai J. Math.} \textbf{18} (2020), 1841--1855. \href{https://thaijmath.com/index.php/thaijmath/article/view/1106}{Journal article}.
\bibitem{Shmalo} Y.~Shmalo, Constant powered-distance sums on a circle: regular polygons with at most eighteen vertices, preprint, Zenodo, version~1, 3 December 2026. \href{https://doi.org/10.5281/zenodo.24787840}{doi:10.5281/zenodo.24787840}.
\bibitem{DR} M.~A. Dritschel and J.~Rovnyak, The operator Fej\'er--Riesz theorem, \href{https://arxiv.org/abs/0903.3639}{arXiv:0903.3639}, 2009.
\bibitem{DLMF} F.~W.~J. Olver et al., eds., \emph{NIST Digital Library of Mathematical Functions}, Chapter~18. \url{https://dlmf.nist.gov/18}.
\bibitem{ABC} P.~Ahern, J.~Bruna and C.~Cascante, $H^p$-theory for generalized $M$-harmonic functions in the unit ball, \emph{Indiana Univ. Math. J.} \textbf{45} (1996), 103--135. \href{https://doi.org/10.1512/iumj.1996.45.1961}{doi:10.1512/iumj.1996.45.1961}.
\bibitem{TW} L.~N. Trefethen and J.~A.~C. Weideman, The exponentially convergent trapezoidal rule, \emph{SIAM Rev.} \textbf{56} (2014), 385--458. \href{https://doi.org/10.1137/130932132}{doi:10.1137/130932132}.
\bibitem{Bornemann} F.~Bornemann, Accuracy and stability of computing high-order derivatives of analytic functions by Cauchy integrals, \emph{Found. Comput. Math.} \textbf{11} (2011), 1--63. \href{https://doi.org/10.1007/s10208-010-9075-z}{doi:10.1007/s10208-010-9075-z}.
\bibitem{archive} T.~Khandhawit, \emph{Computational Certificates for the Nikolov--Rafailov Conjecture to 607}, software, version~1.0.0, Zenodo, 9 December 2026. \href{https://doi.org/10.5281/zenodo.25012929}{doi:10.5281/zenodo.25012929}.
\bibitem{Arb} F.~Johansson, Arb: efficient arbitrary-precision midpoint-radius interval arithmetic, \emph{IEEE Trans. Comput.} \textbf{66} (2017), 1281--1292. \href{https://doi.org/10.1109/TC.2017.2690633}{doi:10.1109/TC.2017.2690633}.
\end{thebibliography}
\end{document}